\documentclass[12pt,a4paper,reqno]{amsart}
\usepackage{geometry}
\usepackage[T1]{fontenc}

\usepackage{enumerate, mathabx, mathtools}
\usepackage{amsthm, amsmath, amsfonts, amssymb}

\newcommand{\R}{\mathbb{R}}

\newcommand{\Sph}{\mathbb{S}}
\newcommand{\1}{\mathbf{1}}
\usepackage{cite}
\usepackage{amssymb, amsmath, amsthm, enumerate, mathtools}
\usepackage{color}
\usepackage[dvipsnames]{xcolor}
\usepackage{graphicx}
\usepackage{tikz}

\usepackage{subcaption} 
\usepackage{caption}

\usepackage[thinlines]{easytable}

\usepackage{mathabx} 
\usepackage{esint} 
\usepackage{bm}
\usepackage{tikz}
\usepackage{tikz-3dplot}
\usepackage[normalem]{ulem}

\usetikzlibrary{calc,patterns,angles,quotes}

\usepackage{hyperref}
\usepackage{cite}

\usepackage{etoolbox}

\preto{\section}{}

\makeatletter
\@addtoreset{theorem}{section}
\makeatother

\usepackage{url}

\pdfoutput=1
\usepackage[latin1]{inputenc}
\usepackage{ae,aecompl,amsbsy,amssymb,amsmath,amsthm,
eurosym,amsfonts,epsfig,graphicx,graphics,verbatim,enumerate,color}
\usepackage{hyperref}
\hypersetup{colorlinks=true,linkcolor=blue}
\usepackage{tikz}
\usetikzlibrary{arrows, calc, positioning, decorations.markings}
\tikzset{
    between/.style args={#1 and #2}{
         at = ($(#1)!0.5!(#2)$)
    }
}

\let\oldaddcontentsline\addcontentsline

\newcommand{\starttocentries}{\let\addcontentsline\oldaddcontentsline}

\usepackage{enumitem}

\theoremstyle{plain}
\newtheorem{theorem}{Theorem}[section]

\newtheorem{lemma}[theorem]{Lemma}

\newtheorem{corollary}[theorem]{Corollary}
\newtheorem{remark}[theorem]{Remark}

\theoremstyle{definition}

\theoremstyle{remark}

\begin{document}
\date{}
\title[Factorisation, Brascamp--Lieb, and Multilinear Kakeya]{Factorisation, Brascamp--Lieb and Multilinear Kakeya via optimal mass transport}
\author{Silouanos Brazitikos and Anthony Carbery}

\begin{abstract}
In this paper we study the method of factorisation in the context of Brascamp--Lieb inequalities and multilinear Kakeya problems using optimal mass transport. We give semi-explicit factorisation statements equivalent to gaussian-extremisable Brascamp--Lieb inequalities, and note that these extend to factorisation statements for multilinear Kakeya inequalities almost for free. We explore this further in the setting of Kakeya--Brascamp--Lieb inequalites and curved versions thereof, and give an answer to a question of Tao concerning endpoint curved multilinear Kakeya inequalities. 
\end{abstract}

\address{Silouanos Brazitikos, Department of Mathematics and Applied Mathematics, University of Crete, Voutes Campus, 70013 Heraklion, Greece}
\email{silouanb@uoc.gr}
\address{Anthony Carbery, School of Mathematics and Maxwell Institute for Mathematical Sciences, University of Edinburgh, James Clerk Maxwell Building, Peter Guthrie Tait Rd, Kings Buildings, Edinburgh EH9 3FD, Scotland}
\email{A.Carbery@ed.ac.uk}


\maketitle
\setcounter{tocdepth}{2}
%
%

\section{Introduction}\label{sec:intro}
In this paper we consider Brascamp--Lieb inequalities, the method of factorisation, and applications to multilinear Kakeya problems. We utilise optimal mass transport, which has a long history in the study of Brascamp--Lieb inequalities going back at least to seminal work of Barthe \cite{MR1650312}. What is novel in this paper is its application to factorisation problems.

Brascamp--Lieb inequalities take the form 
\begin{equation}\label{eq:BL} 
\int_{\mathbb{R}^n} \prod_{j=1}^m f_j(B_jx)^{p_j} {\rm d} x \leq C  \prod_{j=1}^m \left(\int_{H_j} f_j\right)^{p_j}\end{equation}
where $f_j \geq 0$, $B_j : \mathbb{R}^n \to H_j$ are linear surjections onto subspaces $H_j$ of $\mathbb{R}^n$ and the exponents $p_j$ are positive. In this paper we work primarily with such inequalities with finite constant $C = C(\{B_j, p_j\})$ of boundedness. See \cite{BCCT} for an extensive discussion of such inequalities.

According to \cite{CHV1} each such Brascamp--Lieb inequality has an equivalent expression as a certain factorisation statement for functions in certain $L^p$-spaces defined on $\mathbb{R}^n$. However, with few exceptions (see \cite{CHV1}), explicit formulations of such factorisation statements have been elusive, and indeed the statements are purely existential. In particular, for even the simplest geometric Brascamp--Lieb inequalities which are not essentially of Loomis--Whitney form, explicit factorisation statements are not known. For example, Ball's planar rank-one geometric Brascamp--Lieb inequality \cite{MR1008726} 
\[ \int_{\mathbb{R}^2} f_1(\langle x, u_1 \rangle)^{2/3}f_2(\langle x, u_2 \rangle)^{2/3}f_3(\langle x, u_3 \rangle)^{2/3} {\rm d} x \leq \left(\int_{\mathbb{R}} f_1 \right)^{2/3} \left(\int_{\mathbb{R}} f_2 \right)^{2/3} \left(\int_{\mathbb{R}} f_3 \right)^{2/3}, \] 
where $u_1, u_2, u_3$ are unit vectors at mutual angles $2 \pi/3$, has the equivalent statement that for all nonnegative $G \in L^2(\mathbb{R}^2)$, there exist nonnegative measurable functions $g_1, g_g, g_3$
on $\mathbb{R}^2$ such that 
\[ G(x) \leq g_1(x)^{1/3}  g_1(x)^{1/3}  g_1(x)^{1/3} \;\; {\rm a.e.} \]
and such that for $j = 1,2,3$,
\[ {\rm ess \; sup}_s \int_\mathbb{R} g_j(s u_j + t u_j^\perp) {\rm d} t \leq \|G\|_2.\] 
Geometric Brascamp--Lieb inequalities more generally are those where for each $j$, $B_jB_j^\ast =I_{H_j}$ and the datum $\{B_j, p_j\}$ satisfies $\sum_{j=1}^m p_j B_j^\ast B_j = I$. In such a case the constant $C(\{B_j, p_j\})=1$, and the standard gaussians $e^{-\pi|x|^2}$ exhaust the inequality, see \cite{MR1008726} and \cite{MR1650312}.

In this paper we provide semi-explicit formulations of this and similar such factorisation statements which relate to geometric, and, more generally, gaussian-extremisable Brascamp--Lieb inequalities. The reason we describe these statements as semi-explicit is that they involve the solution of a certain explicit mass transport problem. While the solutions to such mass transport problems are not in general themselves explicit, they are nevertheless amenable to numerical approximation and are not purely existential in nature. We remark that a principal difference between our deployment of optimal mass transport in comparison with that of Barthe \cite{MR1650312} is that we use a single mass transport in the underlying space $\mathbb{R}^n$ rather than multiple mass transports in the different subspaces $H_j$. We also observe that our factorisation statements are established directly, without any appeal to their Brascamp--Lieb equivalents, and thus provide independent proofs of the Brascamp--Lieb equivalents.

To set the scene we state a factorisation theorem for the geometric Brascamp--Lieb case.

\begin{theorem}[Factorisation for Geometric Brascamp--Lieb inequalities]\label{theorem:main_BL_prior}
Let $H$ be a finite-dimensional Hilbert space and $B_j:H \to H_j$ be orthogonal projection onto a subspace $H_j$ of $H$. 
Suppose that $p_j >0$ are such that
\begin{equation*}\label{eq:basic_assumption}
\sum_{j=1}^m p_j B_j^\ast B_j =I_H.
\end{equation*}
Let $\sum_j p_j = q \geq 1$, and suppose  
that $G\in L^{q'}$ is nonnegative, smooth and rapidly decaying with $\|G\|_{q'} =1$. Let $\Psi(x)$ be the optimal mass transport potential such that 
\[G(x)^{q'} =  e^{-\pi | \nabla \Psi(x)|^2} \det {\rm Hess} \, \Psi(x) \mbox{ a.e.}.\] 

Set
\[ g_j(x) = 
e^{-\pi \langle S_j \nabla \Psi(x), S_j \nabla \Psi (x) \rangle} \det\nolimits_{H_j^\perp} (S_j \, {\rm Hess} \,  \Psi(x)  S_j^\ast)\]
where $S_j$ is orthogonal projection onto $H_j^\perp$. Then we have
\begin{equation*}\label{eq:BL_fact}
G(x) \leq \prod_{j=1}^m g_j(x)^{p_j/q} \; \rm { a.e.} \end{equation*}
and, for all $j$ and almost every $\xi \in H_j$, 
\[   \int_{H_j^\perp} g_j(\xi + \eta) {\rm d} \eta = 1.\]
\end{theorem}
See Section~\ref{sec:BL} for the proof. Most of the results of the paper are variations on the argument contained there.

The results we obtain apply in particular to affine-invariant Loomis--Whitney inequalities of the form
\[ \int_{\mathbb{R}^n} \prod_{j=1}^n f_j(\pi_{{\omega_j}^\perp} x)^{1/(n-1)} {\rm d} x \leq |\omega_1 \wedge \cdots \wedge \omega_n|^{-1/(n-1)}  \prod_{j=1}^n \left(\int_{\omega_j^\perp} f_j\right)^{1/(n-1)}\] 
where $\pi_{{\omega_j}^\perp}$ is projection onto $\omega_j^\perp$ and $\omega_j$ is a unit vector in $\mathbb{R}^n$. In this setting it is not hard to find explicit equivalent factorisation statements (see \cite{CHV1}), but the striking feature of those we describe here is that they enjoy a certain stability under perturbations which allows us naturally to pass to the setting of  multilinear Kakeya inequalities. 

One way to formulate the multilinear Kakeya inequality is
that there is a finite constant $C_n$ such that 
\[ \int_{\mathbb{R}^n} \left(\int_{\mathbb{S}^{n-1} \times \dots \times \mathbb{S}^{n-1}}\prod_{j=1}^n f_j(\omega_j, \pi_{{\omega_j}^\perp} x)|\omega_1 \wedge \cdots \wedge \omega_n| {\rm d} \sigma_1(\omega_1) \dots  {\rm d} \sigma_n(\omega_n)\right)^{1/(n-1)} {\rm d} x \]
\[ \leq C_n  \prod_{j=1}^n \left(\int_{\mathbb{S}^{n-1}} \int_{{\omega^\perp}} f_j(\omega, \xi) \; {\rm d} \xi {\rm d} \sigma_j(\omega) \right)^{1/(n-1)}\] 
holds, where $\sigma_j$ is an arbitrary $\sigma$-finite measure on $\mathbb{S}^{n-1}$. The only known proofs of this endpoint inequality (see for example \cite{Guth} and \cite{CV}) use algebraic topology, specifically the Borsuk--Ulam theorem or more sophisticated variants thereof. Using optimal mass transport we here establish a factorisation statement which implies an inferior multilinear Kakeya inequality 
\[ \int_{\mathbb{R}^n} \left(\int_{\mathbb{S}^{n-1} \times \dots \times \mathbb{S}^{n-1}}\prod_{j=1}^n f_j(\omega_j, \pi_{{\omega_j}^\perp} x)|\omega_1 \wedge \cdots \wedge \omega_n|^{2} {\rm d} \sigma(\omega_1) \dots  {\rm d} \sigma(\omega_n)\right)^{1/(n-1)} {\rm d} x \]
\[ \leq D_n  \prod_{j=1}^n \left(\int f_j\right)^{1/(n-1)},\] 
see Corollary~\ref{cor:suboptMK}. This has the ``wrong'' exponent $2$ on the wedge product term, but it nevertheless suffices in cases where there is transversality (i.e. when $|\omega_1 \wedge \cdots \wedge \omega_n| \sim 1$). The argument goes by exploiting the stability under perturbations of the argument for Brascamp--Lieb in the setting of affine-invariant Loomis--Whitney. 

Despite this philosophical dependence of the multilinear Kakeya estimates on the study of factorisation for Brascamp--Lieb, the reader interested primarily in multilinear Kakeya inequalities can safely skip directly to Section~\ref{sec:MK} for an essentially independent treatment. In the case of lines, the analysis yields bounds which are optimal with respect to the dimension.

In Section~\ref{sec:curved} we turn to curved geometry, and in particular give an answer to a question of Tao \cite{tao2019} concerning endpoint multilinear Kakeya inequalites for curves. We also establish a multilinear Kakeya inequality for curves which is weighted by the power $2$ of the natural determinant, as in the previous display. We further show by means of an example that this power is sharp for the generality of the statement.

After the work on this paper was essentially completed, we became aware of the preprint \cite{he2026endpointcurvedkakeyabrascampliebinequalities} which also deals with multilinear Kakeya inequalities using mass transport techniques.

{\em Structure of the paper.} In Section~\ref{sec:BL} we study factorisations for gaussian-extremisable Brascamp--Lieb inequalites using optimal mass transport. We note that in the case of affine-invariant Loomis--Whitney inequalities, these factorisations enjoy natural stability properties under perturbations. We then go on to observe that, almost for free, they generate factorisations for multilinear Kakeya inequalities involving flat lines. In Section~\ref{sec:MK} we go on to develop the techniques in the setting of multilinear Kakeya--Brascamp--Lieb inequalities involving $k_j$-planes. In Section~\ref{sec:curved} we further extend the scope of the previous sections to the setting of curved manifolds. Finally, in Section~\ref{sec:appendix} we prove some lemmas of a linear-algebraic nature which we used earlier.

\section{Factorisation for gaussian-extremisable Brascamp--Lieb inequalities, and Optimal Mass transport}\label{sec:BL}
\subsection{Gaussian-extremisable Brascamp--Lieb inequalities}In what follows, $H$ and $H_j$ are finite-dimensional Hilbert spaces, and the indices $p_j>0$ and $q$ satisfy $q:= \sum_{j=1}^m p_j \geq 1$. 

Suppose that $B_j : H \to H_j$ are linear surjections for $ 1 \leq j \leq m$, and that $A_j:H_j \to H_j$ are positive-definite linear maps. Let
\[ M = \sum_{j=1}^m p_j B_j^\ast A_j B_j \]
which is strictly positive, and suppose that for all $j$,  
\[ B_jM^{-1}B_j^\ast = A_j^{-1}.\]
This assumption is equivalent to the Brascamp--Lieb  inequality with datum $\{B_j, p_j\}$ being gaussian-extremisable with extremisers $f_j(y) = e^{-\pi \langle A_j y, y \rangle}$, see \cite{BCCT}. 

Let $E_j = M^{-1/2} \, {\rm im} \, B_j^\ast$, and let $S_j: H \to E_j^\perp$ be orthogonal projection onto $E_j^\perp$. We can state our main theorem concerning factorisation for gaussian-extremisable Brascamp--Lieb inequalities:

\begin{theorem}[Factorisation for Brascamp--Lieb inequalities]\label{theorem:main_BL}
Suppose that $B_j : H \to H_j$ for $1 \leq j \leq m$ are linear surjections and that $A_j:H_j\to H_j$ is positive-definite. Suppose that
\begin{equation}\label{eq:basic_assumption}
\sum_{j=1}^m p_j B_j^\ast A_j B_j =M \mbox{ and that for all $j$, } B_jM^{-1}B_j^\ast = A_j^{-1}.
\end{equation}
Suppose that 
\[ \frac{\prod_{j=1}^m (\det A_j)^{p_j/2}}{\det (\sum_{j=1}^m p_j B_j^\ast A_j B_j)^{1/2}} := K\]
Suppose that $G\in L^{q'}$ is nonnegative and $\|G\|_{q'} =1$. By density we may assume $G$ is smooth, strictly positive and rapidly decaying. Let $\Psi = \Psi_{G,M}(x)$ be the optimal mass transport potential such that 
\[(\det M)^{-1/2}G(M^{-1/2} \, x)^{q'} =  e^{-\pi | \nabla \Psi(x)|^2} \det {\rm Hess} \, \Psi(x) \mbox{ a.e.},\] so that 
\[ G(x)^{q'} = (\det M) ^{1/2} e^{-\pi \langle \nabla \Psi(M^{1/2} x), \nabla \Psi(M^{1/2}x) \rangle} \det {\rm Hess} \, \Psi(M^{1/2}x) \mbox{ a.e. }\]

Set
\[ g_j(x) = \frac{(\det M)^{1/2}}{(\det A_j)^{1/2}}
e^{-\pi \langle S_j \nabla \Psi(M^{1/2}x), S_j \nabla \Psi (M^{1/2}x) \rangle} \det\nolimits_{E_j^\perp} (S_j \, {\rm Hess} \,  \Psi(M^{1/2}x)  S_j^\ast)\]
where $E_j$ and $S_j$ are defined above. Then we have
\begin{equation}\label{eq:BL_fact}
G(x) \leq K^{1/q} \prod_{j=1}^m g_j(x)^{p_j/q} \; \rm { a.e.} \end{equation}
and, for all $j$ and all test functions $\psi:H_j\to\mathbb{R}$,
\begin{equation}\label{eq:BL_int}
\int {g}_j(x) \psi(B_jx) {\rm d} x = \int_{H_j} \psi.
\end{equation}
\end{theorem}
{\bf Remarks.} 
\begin{enumerate}
\item[(i)]
If $B_j:H \to H_j$ is an orthogonal projection, then the identity \eqref{eq:BL_int} takes the simpler form
\[   \int_{H_j^\perp} g_j(\xi + \eta) {\rm d} \eta = 1 \; \mbox { for almost every } \; \xi \in H_j.\]
\medskip
\item[(ii)]
If in addition $A_j =I$ for all $j$ and $M=I$, then we simply take
\[ g_j(x) =
e^{-\pi \langle S_j \nabla \Psi(x), S_j \nabla \Psi (x) \rangle} \det\nolimits_{H_j^\perp} (S_j \, {\rm Hess} \,  \Psi(x)  S_j^\ast)\]
where $S_j$ is orthogonal projection onto $H_j^\perp$ and where $\Psi$ satisfies 
\[ G(x)^{q'} =  e^{-\pi | \nabla \Psi(x)|^2} \det {\rm Hess} \, \Psi(x).\] 
In particular, from this we may read off factorising $g_j$ for Ball's planar and other geometric Brascamp--Lieb inequalities, as in the Introduction.
\medskip
\item[(iii)]
Using duality and H\"older's inequality, it is readily verified that \eqref{eq:BL_fact} and \eqref{eq:BL_int} together imply the Brascamp--Lieb inequality \eqref{eq:BL} for datum $\{B_j, p_j\}$ with constant $K$.
\end{enumerate}

\medskip
\noindent
Before we begin the proof we set up some notational preliminaries and elementary linear-algebraic observations.

\medskip
\noindent
{\em Notational preliminaries for the proof.} As above, let $E_j = M^{-1/2} \, {\rm im} \, B_j^\ast$, and let $S_j: H \to E_j^\perp$ be orthogonal projection onto $E_j^\perp$. 
Let $R_j : H \to H_j$, $R_j := A_j^{1/2} B_j M^{-1/2}$. Then, as is easily checked, $R_j R_j^\ast :H_j \to H_j$ is the identity on $H_j$ and ${\rm im} \, R_j^\ast = M^{-1/2} \, {\rm im} \, B_j^\ast = E_j$. Let $V_j:E_j \to H_j$ be defined by $V_j = R_j|_{E_j}$. Then $V_j^\ast : H_j \to E_j$ is given by $V_j^\ast x = R_j^\ast x$ for all $x \in H_j$, and $V_j^\ast$ is an isometry. Moreover, $V_j V_j^\ast = R_jR_j^\ast =I_{H_j}$. 
Thus $V_j$ and $V_j^\ast$ are mutual inverses, and $V_j$ is also an isometry. We claim that $T_j := V_j^\ast R_j$ is orthogonal projection onto $E_j$. Indeed, for all $x \in H$, 
$V_j^\ast R_jx \in E_j$, and if $y \in E_j$, we have
\[ \langle x - V_j^\ast R_jx, y \rangle = \langle x,y \rangle - \langle x, R_j^\ast V_j y \rangle = \langle x,y \rangle - \langle x, V_j^\ast V_j y \rangle = \langle x,y \rangle - \langle x, y \rangle = 0,\]
establishing the claim.

Finally, we also have
\begin{equation}\label{eq:identity}
\sum_{j=1}^m p_j T_j^\ast T_j =  \sum_{j=1}^m p_j (V_j^\ast R_j)^\ast (V_j^\ast R_j)=  \sum_{j=1}^m p_j R_j^\ast V_j V_j^\ast R_j =  \sum_{j=1}^m p_jR_j^\ast R_j = I_H,
\end{equation}
by \eqref{eq:basic_assumption}.

We also record the following well-known and elementary lemma (proved in the appendix below for completeness). 

\begin{lemma}\label{lemma:det}
Suppose that $S_j:H \to F_j$ is orthogonal projection onto a subspace $F_j$ of $H$ and that $\sum_{j=1}^m \alpha_j S_j^\ast S_j = I_H$. Let $A:H \to H$ be positive-definite. Then we have
\begin{equation}\label{eq:basic}
\det\nolimits_{H} A \leq \prod_{j=1}^m  (\det\nolimits_{F_j} S_j A S_j^\ast)^{\alpha_j}.\end{equation}
\end{lemma}
{\em Proof of Theorem~\ref{theorem:main_BL}.}
For inequality \eqref{eq:BL_fact} we need to see that 
\[(\det M) ^{1/2q'} e^{-\frac{\pi}{q'} \langle \nabla \Psi(M^{1/2} x), \nabla \Psi(M^{1/2}x) \rangle} \det {\rm Hess} \, \Psi(M^{1/2}x)^{1/q'}\] 
\[\leq
K^{1/q}\prod_{j=1}^m\left(\frac{(\det M)^{1/2}}{(\det A_j)^{1/2}}
e^{-\pi \langle S_j \nabla \Psi(M^{1/2}x), S_j \nabla \Psi (M^{1/2}x) \rangle} \det\nolimits_{E_j^\perp} (S_j \, {\rm Hess} \,  \Psi(M^{1/2}x)  S_j^\ast)\right)^{p_j/q}.
\] 
For this we show separately that
\begin{itemize}
\item 
\[ (\det M)^{1/2q'} =  K^{1/q} \prod_{j=1}^m  
\frac{(\det M)^{p_j/2q}}{(\det A_j)^{p_j/2q}},\]

\item
 \[ e^{-\frac{\pi}{q'} \langle  \nabla \Psi(M^{1/2}x),  \nabla \Psi(M^{1/2}x) \rangle} =
e^{- \pi \sum_{j=1}^m \frac{p_j}{q}\langle S_j  \nabla \Psi(M^{1/2}x), S_j \nabla \Psi (M^{1/2}x) \rangle}\]
and
\item 
\[  \det  {\rm Hess} \, \Psi(M^{1/2}x)^{1/q'}  \leq  \prod_{j=1}^m \det\nolimits_{E_j^\perp} (S_j \, {\rm Hess} \,  \Psi(M^{1/2}x)  S_j^\ast)^{p_j/q}.\]
\end{itemize}

\medskip
\noindent
The first of these is immediate from the definition of $K$ and the exponent $q$. 

\medskip
\noindent
For the second it suffices to show that for all $y$ we have
\[ \sum_{j=1}^m \frac{p_j}{q}\langle S_j  y, S_j y \rangle = \frac{1}{q'} \langle  y, y \rangle\]
or equivalently
\[ \sum_{j=1} p_j S_j^\ast  S_j  = (q-1)I_H .\] 
We have seen above that $T_j:=V_j^\ast A_j^{1/2} B_j M^{-1/2}$ is orthogonal projection on $E_j$, so $S_j^\ast S_j = I_H - T_j^\ast T_j$, and from this the desired identity for $S_j$ reduces to $\sum_j p_j T_j^\ast T_j =I_H$, which we also saw above in \eqref{eq:identity}.

This calculation also allows us to apply Lemma~\ref{lemma:det} to directly obtain the the third bullet point. 

\medskip
\noindent
For the test function identities \eqref{eq:BL_int},
we calculate:
\[ \int g_j(x) \psi(B_jx) {\rm d} x =  (\det M)^{-1/2} \int g_j(M^{-1/2} x) \psi(B_j M^{-1/2} x) {\rm d} x \]
\[=  (\det M)^{-1/2} \int g_j(M^{-1/2} x) (\psi\circ A_j^{-1/2} \circ V_j)(V_j^\ast A_j^{1/2}B_j M^{-1/2} x) {\rm d} x \]
\[ =  (\det M)^{-1/2} \int_{E_j} \int_{E_j^\perp} g_j(M^{-1/2} (\xi + \eta)) (\psi\circ A_j^{-1/2} \circ V_j)(\xi) \, {\rm d} \eta \, {\rm d} \xi  \]
since $V_j^\ast A_j^{1/2}B_j M^{-1/2}$ is orthogonal projection onto $H_j$. Now we claim that for each fixed $\xi \in E_j$ we have
\begin{equation}\label{eq:proj} 
\int_{E_j^\perp} g_j(M^{-1/2} (\xi + \eta))  {\rm d} \eta = \frac{(\det M)^{1/2}}{(\det A_j)^{1/2}},\end{equation}
and, accepting this claim, we obtain 
\[ \int g_j(x) \psi(B_jx) {\rm d} x =  (\det M)^{-1/2}  \frac{(\det M)^{1/2}}{(\det A_j)^{1/2}} \int_{E_j} (\psi \circ A_j^{-1/2} \circ V_j)
= \int_{H_j} \psi\]
since $V_j: E_j \to H_j$ is an isometry.

\medskip
\noindent
It therefore suffices to show that for all $\xi \in E_j$, 
\[ \int_{E_j^\perp} e^{- \pi \langle S_j \nabla \Psi(M^{1/2}M^{-1/2} (\xi + \eta)), S_j \nabla \Psi (M^{1/2}M^{-1/2} (\xi + \eta)) \rangle} \det\nolimits_{E_j^\perp} (S_j \, {\rm Hess} \,  \Psi(M^{1/2}M^{-1/2} (\xi + \eta)) S_j^\ast){\rm d} \eta = 1,\]
i.e.
\[ \int_{E_j^\perp} e^{- \pi \langle S_j \nabla \Psi( (\xi + \eta)), S_j \nabla \Psi ( (\xi + \eta)) \rangle} \det\nolimits_{E_j^\perp} (S_j \, {\rm Hess} \,  \Psi( (\xi + \eta)) S_j^\ast){\rm d} \eta = 1.\]
Note that 
$\nabla\Psi$ is a diffeomorphism of $H$ onto itself (see for example \cite[Corollary~5]{CorderoErausquinFigalli}).
It follows that  $\Psi$ has positive-definite Hessian and
$\Psi(x)/|x|\to\infty$ as $|x|\to\infty$.
This means that the mapping
$\eta\mapsto S_j\nabla\Psi(\xi+\eta)$ is a
diffeomorphism of $E_j^\perp$ onto itself. The Jacobian determinant for the mapping
\[ \eta \mapsto S_j \nabla \Psi( (\xi + \eta))\]
from $E_j^\perp$ to $E_j^\perp$
is precisely
\[\det\nolimits_{E_j^\perp} (S_j \, {\rm Hess} \,  \Psi( (\xi + \eta)) S_j^\ast),\]
and then we appeal to the fact that $\int_{E_j^\perp} e^{- \pi |z|^2} {\rm d} z =1$.
\qed

\subsection{Factorisation for affine-invariant Loomis--Whitney inequalities leading to multilinear Kakeya inequalities}\label{sec:AILW}
The results of the previous section apply directly to the setting of affine-invariant Loomis--Whitney inequalities. 
Let $\{\omega_j\}_{j=1}^n$ be a fixed set of $n$ linearly independent unit vectors in $H =\mathbb{R}^n$. Let $B_j: H \to \omega_j^\perp$ be orthogonal projection. Affine-invariant Loomis--Whitney inequalities take the form
\[ \int_{\mathbb{R}^n} \prod_{j=1}^n f_j(B_jx)^{1/(n-1)} {\rm d} x \leq |\omega_1 \wedge \cdots \wedge \omega_n|^{-1/(n-1)} \prod_{j=1}^n \left(\int_{\omega_j^\perp} f_j\right)^{1/(n-1)}.\]
Let $\Omega: H \to H$ be the linear map taking $e_j$ to $\omega_j$ for all $j$, and let $M= (\Omega \, \Omega^\ast)^{-1}$. Then we have
\[ \sum_{j=1}^n \frac{1}{n-1}B_j^\ast (B_j M^{-1} B_j^\ast)^{-1} B_j =M.\]
Simple calculations give \[(\det M)^{-1/2} = \det (B_jM^{-1}B_j^\ast)^{1/2} = \det \Omega =|\omega_1 \wedge \cdots \wedge \omega_n|,\]
so that $K := (\det M)^{-1/2} \prod_j (\det B_jM^{-1}B_j^\ast)^{-1/2(n-1)}
= |\omega_1 \wedge \cdots \wedge \omega_n|^{-1/(n-1)}$.

\medskip
\noindent
Note also that $E_j^\perp = {\rm span} \, (M^{1/2} \omega_j)$, and moreover that 
\[ \langle M^{1/2} \omega_j, M^{1/2} \omega_k \rangle = \langle  \omega_j, M \omega_k \rangle 
=  \langle  \omega_j, {\Omega^\ast}^{-1} \Omega^{-1} \omega_k \rangle = \langle \Omega^{-1} \omega_j, \Omega^{-1} \omega_k \rangle = \langle e_j , e_k \rangle =1,\]
so that $\{M^{1/2} \omega_j\}$ is an orthonormal basis.

\medskip
\noindent
While there are already simple explicit factorisation equivalents to affine-invariant Loomis--Whitney inequalities (see \cite{CHV1}), they are somewhat inflexible, and, as we will see below, it will prove beneficial to study those obtained above.

\medskip
\noindent
We prepare to apply Theorem~\ref{theorem:main_BL}. In this case, for given nonnegative $G \in L^n$ with $\int G^n=1$, we let $\Phi$ be the optimal mass transport potential so that 
\[ G(x)^n = |\omega_1 \wedge \cdots \wedge \omega_n|^{-1}e^{-\pi \langle \nabla \Phi(M^{1/2}x), \nabla \Phi(M^{1/2}x) \rangle} \det {\rm Hess } \, \Phi(M^{1/2}x).\]

We thus set
\[ g_j(x) := e^{-\pi |\langle \nabla \Phi(M^{1/2}x) , \, M^{1/2} \omega_j \rangle|^2} 
|\langle M^{1/2} \omega_j , \,  {\rm Hess} \,  \Phi(M^{1/2}x) M^{1/2} \omega_j \rangle|.\]
This choice achieves the desired factorisation properties for $G(x)^n$ as we have seen above. Explicitly, we have
\[ G(x)^n |\omega_1 \wedge \dots \wedge \omega_n| \leq \prod_{j=1}^m g_j(x) \; \rm { a.e.} \]
and for all $j$ and for almost all $\xi \perp \omega_j$ we have
\[ \int_\mathbb{R} g_j(\xi + t \omega_j) {\rm d}t  =1.\]

\subsubsection{Stability of factorisation for affine-invariant Loomis--Whitney}
Fix $\{\omega_j\}_{j=1}^n$, $\Omega$ and $M$ as above.
Given nonnegative $G \in L^n$ with $\int G^n=1$, we let $\Phi$ be the optimal mass transport potential so that 
\[ G(x)^n = |\omega_1 \wedge \cdots \wedge \omega_n|^{-1} e^{-\pi \langle \nabla \Phi(M^{1/2}x), \nabla \Phi(M^{1/2}x) \rangle} \det {\rm Hess } \, \Phi(M^{1/2}x),\]
as above. For $e \in \mathbb{S}^{n-1}$ set
\[ H_e(x) := \lambda e^{-\pi |\lambda \langle \nabla \Phi(M^{1/2}x) , \, M^{1/2} e \rangle|^2}  |\langle M^{1/2} e , \,  {\rm Hess} \,  \Phi(M^{1/2}x) M^{1/2} e \rangle|,\]
where $\lambda>0$ is some dimensional parameter (so that when $\lambda =1$, $H_{\omega_j} = g_j$ from above). Consider, for $\xi \perp e$, 
\[ \int_\mathbb{R} H_e(\xi + t e) {\rm d}t = 
\lambda \int_\mathbb{R} e^{-\pi |\lambda \langle \nabla \Phi(M^{1/2}(\xi + t e)) , \, M^{1/2} e \rangle|^2} |\langle M^{1/2} e , \,  {\rm Hess} \,  \Phi(M^{1/2}(\xi + te)) M^{1/2}e \rangle| {\rm d}t.\]
Now, with \[s(t) := \lambda \langle \nabla \Phi(M^{1/2}(\xi + t e)) , \, M^{1/2} e \rangle,\]
we have $s'(t) = \lambda 
\langle  M^{1/2} e , \,  {\rm Hess} \,  \Phi(M^{1/2}(\xi + t  e)  M^{1/2} e \rangle$. Consequently, for almost all $\xi \perp e$ we have
\[  \int_\mathbb{R} H_e(\xi + t e) {\rm d}t = 1.\]
Note that this identity is valid without any restriction whatsoever on $e \in \mathbb{S}^{n-1}$. This observation is the key to unlocking the application to multilinear Kakeya.

\medskip
\noindent
To begin to exploit this flexibility, continue to fix $\{\omega_j\}_{j=1}^n$, $\Omega$ and $M$ as above. Define $H_e$ as above. Suppose now that $\{\nu_j\}_{j=1}^n$ is another fixed set of $n$ linearly independent unit vectors in $H$ which satisfies the perturbative assumption
\begin{equation}\label{eq:perturb}
|M^{1/2}(\omega_j- \nu_j)|\leq  1/(3n)
\end{equation}
for all $j$. We shall show that $\{H_{\nu_j}\}$, with the choice 
\[\lambda^{-1}=1+ \frac{1}{3n^{1/2}},\] 
provides an (approximate) sub-factorisation of $G$ for the affine-invariant Loomis--Whitney inequality for $\{\nu_j\}_{j=1}^n$.

\medskip
\noindent
In the first place, we have, by the above comments, that for each $\xi$ orthogonal to $\nu_j$,
\[ \int_\mathbb{R} H_{\nu_j}(\xi + t \nu _j) {\rm d} t =1,\]
and we assert that we also have
\begin{equation}\label{eq:fact_gen}
G(x)^n \leq \lambda^{-n} \frac{|\omega_1 \wedge \dots \wedge \omega_n|}{|\nu_1 \wedge \dots \wedge \nu_n|^2} \prod_{j=1}^n H_{\nu_j}(x)\leq 2 \lambda^{-n} \,|\nu_1 \wedge \dots \wedge \nu_n|^{-1}\prod_{j=1}^n H_{\nu_j}(x)
\end{equation}
provided that \eqref{eq:perturb} holds. This will provide our desired sub-factorisation.

\medskip
\noindent
We first deal with the second inequality in \eqref{eq:fact_gen}. It suffices to see that, under \eqref{eq:perturb}, we have
\[ \frac{|\omega_1 \wedge \dots \wedge \omega_n|}{|\nu_1 \wedge \dots \wedge \nu_n|} \leq 2.\] 

Indeed, by multilinearity of the wedge product and using the fact that \(\{M^{1/2}\omega_j\}_{j=1}^n\) is an orthonormal basis, we have
\[
\begin{aligned}
&\left|
(M^{1/2}\nu_1\wedge\cdots\wedge M^{1/2}\nu_n)
-
(M^{1/2}\omega_1\wedge\cdots\wedge M^{1/2}\omega_n)
\right|\\
&\qquad\leq \sum_{k=1}^n {n\choose k}\left(\frac{1}{3n}\right)^k
=\left(1+\frac{1}{3n}\right)^n-1.
\end{aligned}
\]
This means that 
\[
\frac{|\nu_1\wedge\cdots\wedge\nu_n|}
{|\omega_1\wedge\cdots\wedge\omega_n|}
=
|M^{1/2}\nu_1\wedge\cdots\wedge M^{1/2}\nu_n|
\geq 2-\left(1+\frac{1}{3n}\right)^n\geq 2-e^{1/3}\geq\frac12,
\]
as desired.

\medskip
\noindent
For the first inequality in \eqref{eq:fact_gen}, we want to see that
\[ |\omega_1 \wedge \dots \wedge \omega_n|^{-1} e^{-\pi |\nabla \Phi(M^{1/2}x)|^2} \det {\rm Hess } \, \Phi(M^{1/2}x) \] 
\[\leq \lambda^{-n}  \,|\nu_1 \wedge \dots \wedge \nu_n|^{-1}  \prod_{j=1}^n \lambda e^{-\pi |\lambda \langle  \nabla \Phi(M^{1/2}x) , \, M^{1/2}\nu_j \rangle|^2} \langle M^{1/2} \nu_j , \, {\rm Hess} \,  \Phi(M^{1/2}x)  M^{1/2} \nu_j \rangle.\]

Now we know that 
\[  \det {\rm Hess } \, \Phi(M^{1/2}x)  \leq 
\left(\frac{|\omega_1 \wedge \dots \wedge \omega_n|}{|\nu_1 \wedge \dots \wedge \nu_n|}\right)^2
\prod_{j=1}^n \langle M^{1/2} \nu_j , \, {\rm Hess} \,  \Phi(M^{1/2}x)  M^{1/2} \nu_j \rangle,\]
by applying Lemma~\ref{lemma:det} with $F_j = {\rm span } \, \{e_j\}$ and $A= {\rm Hess } \, \Phi(M^{1/2}x)$ replaced by $W^\ast M^{1/2} A M^{1/2} W$, where $W$ is the linear map taking $e_j$ to $\nu_j$ for all $j$. It is here that the sub-optimal exponent $2$ on the wedge product term makes its first appearance.

\medskip
\noindent
Moreover, with $y = \nabla \Phi(M^{1/2}x)$, we have, noting the definition of $\lambda$,
\begin{align}\label{eq:lossy}
\left(\sum_{j=1}^n  | \langle y , \, M^{1/2}\nu_j \rangle|^2)\right)^{1/2}\leq \left(\sum_{j=1}^n  | \langle y , \, M^{1/2}\omega_j \rangle|^2\right)^{1/2}+\left(\sum_{j=1}^n  | \langle y , \, M^{1/2}(\omega_j-\nu_j) \rangle|^2\right)^{1/2} \leq \lambda^{-1}|y|
\end{align}
since \(\{M^{1/2}\omega_j\}_{j=1}^n\) forms an orthonormal basis of \(\mathbb R^n\).
Hence, 
\[ e^{- \pi |y|^2} \leq e^{-\pi \lambda^2\sum_{j=1}^n  | \langle y , \, M^{1/2}\nu_j \rangle|^2} = \prod_{j=1}^n 
 e^{-\pi \lambda^2| \langle y , \, M^{1/2}\nu_j \rangle}|^2 = \lambda^{-n}\prod_{j=1}^n \lambda e^{-\pi |\lambda \langle y , \, M^{1/2} \nu_j \rangle|^2}   .\]
Thus,
\[ |\omega_1 \wedge \dots \wedge \omega_n|^{-1} e^{-\pi |\nabla \Phi(M^{1/2}x)|^2} \det {\rm Hess } \, \Phi(M^{1/2}x) \]
\[\leq \lambda^{-n}\frac{|\omega_1 \wedge \dots \wedge \omega_n|}{|\nu_1 \wedge \dots \wedge \nu_n|^2} \prod_{j=1}^n \lambda e^{-\pi |\lambda \langle y , \, M^{1/2} \nu_j \rangle|^2} \langle M^{1/2} \nu_j , \, {\rm Hess} \,  \Phi(M^{1/2}x)  M^{1/2} \nu_j \rangle\]
\[= \lambda^{-n} \frac{|\omega_1 \wedge \dots \wedge \omega_n|}{|\nu_1 \wedge \dots \wedge \nu_n|^2}\prod_{j=1}^n H_{\nu_j}(x),\]
as required. 

\medskip
\noindent
Consequently, we have established:
\begin{theorem}
Fix $\{\omega_j\}_{j=1}^n$, $\Omega$ and $M$ as above.
Given nonnegative $G \in L^n$ with $\int G^n=1$, we let $\Phi$ be the optimal mass transport potential so that 
\[ G(x)^n = |\omega_1 \wedge \dots \wedge \omega_n|^{-1} e^{-\pi \langle \nabla \Phi(M^{1/2}x), \nabla \Phi(M^{1/2}x) \rangle} \det {\rm Hess } \, \Phi(M^{1/2}x).\]
For $e \in \mathbb{S}^{n-1}$ set
\[ H_e(x) := \lambda e^{-\pi |\lambda \langle \nabla \Phi(M^{1/2}x) , \, M^{1/2} e \rangle|^2}  |\langle M^{1/2} e , \,  {\rm Hess} \,  \Phi(M^{1/2}x) M^{1/2} e \rangle|,\]
where $\lambda^{-1}= 1+(3n^{1/2})^{-1}$. Then, for all $e \in \mathbb{S}^{n-1}$ we have that for all $\xi \perp e$,
\begin{equation}\label{eq:identity_gen}
\int_\mathbb{R} H_e(\xi + t e) {\rm d}t = 1.
\end{equation}
Suppose now that $\{\nu_j\}_{j=1}^n$ is another set of $n$ linearly independent unit vectors in $H$ such that \eqref{eq:perturb} holds for all $j$. 
Then we have
\begin{equation*}
G(x)^n \leq  \, \lambda^{-n} \frac{|\omega_1 \wedge \dots \wedge \omega_n|}{|\nu_1 \wedge \dots \wedge \nu_n|^2}\prod_{j=1}^n H_{\nu_j}(x)  \leq  \, 2 \lambda^{-n} {|\nu_1 \wedge \dots \wedge \nu_n|^{-1}}\prod_{j=1}^n H_{\nu_j}(x).
\end{equation*}
\end{theorem}

\subsubsection{Multilinear Kakeya inequalities} 
As an immediate corollary, using duality and H\"older's inequality, we obtain using \eqref{eq:identity_gen} and the second inequality in \eqref{eq:fact_gen} the following ``local'' multilinear Kakeya inequality:
\begin{corollary}[Local multilinear Kakeya theorem]\label{cor:LMKI}
Fix $\{\omega_j\}_{j=1}^n$, $\Omega$ and $M$ as above. Let
\[S(\Omega) = \{ (\nu_1, \dots, \nu_n) \in (\mathbb{S}^{n-1})^n \, : \,  |M^{1/2}(\omega_j- \nu_j)|\leq 1/(3n) \mbox{ for all } j \}. \]
Then we have 
\[ \int_{\mathbb{R}^n} \left(\int_{S(\Omega)}\prod_{j=1}^n f_j(\nu_j, \pi_{{\nu_j}^\perp} x)|\nu_1 \wedge \cdots \wedge \nu_n| {\rm d} \sigma(\nu_1) \dots  {\rm d} \sigma(\nu_n)\right)^{1/(n-1)} {\rm d} x \]
\[ \leq C_n  \prod_{j=1}^n \left(\int f_j\right)^{1/(n-1)},\]
with 
\[
C_n=2^{\frac1{n-1}}
\left(1+\frac1{3\sqrt n}\right)^{\frac n{n-1}}=1+\frac1{3\sqrt{n}}+O(n^{-1})\longrightarrow1,
\]
as $n\to \infty$. 
\end{corollary}
Moreover, by adjusting the above argument slightly, we similarly have an unconditional result. Indeed, taking $\Omega = I =M$, and noting that we always have $|e_j -\nu_j| \leq 2$ in place of \eqref{eq:perturb}, we see that if we instead choose $\lambda^{-1} = 1 + 2n^{1/2}$, then \eqref{eq:lossy} still holds, and we obtain:
\begin{corollary}[Suboptimal multilinear Kakeya theorem]\label{cor:suboptMK}
We have the inequality
\[ \int_{\mathbb{R}^n} \left(\int_{\mathbb{S}^{n-1} \times \dots \times \mathbb{S}^{n-1}}\prod_{j=1}^n f_j(\nu_j, \pi_{{\nu_j}^\perp} x)|\nu_1 \wedge \cdots \wedge \nu_n|^{2} {\rm d} \sigma(\nu_1) \dots  {\rm d} \sigma(\nu_n)\right)^{1/(n-1)} {\rm d} x \]
\[ \leq D_n  \prod_{j=1}^n \left(\int f_j\right)^{1/(n-1)}.\] 
\end{corollary}

{\bf Remarks.}
\begin{itemize}
\item[(i)] 
One may easily establish similar suboptimal affine-invariant multilinear Kakeya-type inequalities in which lines through the origin are replaced by $k_j$ planes, using the same line of reasoning. For these, we consider $E_j \in G_{n,k_j}$, the Grassmannian of all $k_j$-planes in $\mathbb{R}^n$ with the natural probability measure, where $\sum_{j=1}^m k_j = n$. Then we have
\[ \int_{\mathbb{R}^n} \left(\int_{G_{n, l_1} \times \dots \times G_{n, l_m}}\prod_{j=1}^m f_j(E_j, \pi_{{E_j}^\perp} x)|E_1 \wedge \cdots \wedge E_m|^{2} {\rm d} \sigma(E_1) \dots  {\rm d} \sigma(E_m)\right)^{1/(m-1)} {\rm d} x \]
\[ \lesssim_n  \prod_{j=1}^n \left(\int f_j\right)^{1/(m-1)}.\] 
The version of this inequality with optimal exponent $1$ on the wedge product term can be found as a Theorem~1.5 in \cite{Zhang}, where algebraic-topological methods are used. See Section~\ref{sec:MK} below for further inequalities of this type. 
\medskip
\item[(ii)]
Corollary~\ref{cor:LMKI} is a slightly more quantified version of a special case of Theorem~1.10 in \cite{Zhang}, where algebraic-topological methods are used. 
\medskip
\item[(iii)] 
By being a bit more careful with the argument around \eqref{eq:lossy} we can actually show that the constants $D_n$ in Corollary~\ref{cor:suboptMK} are $O(n^{1/2})$, which is optimal in terms of the dimension $n$. See Corollary~\ref{cor:MKdim_indep} below.
\end{itemize}

\section{Factorisation for Multilinear Kakeya--Brascamp--Lieb}\label{sec:MK}
In this section we study multilinear Kakeya--Brascamp--Lieb inequalites from the perspective of factorisation. We give a mass transport proof of the main factorisation theorem for multilinear Kakeya--Brascamp--Lieb, Theorem~\ref{theorem:KBL_fact}, which does not rely upon the substantial machinery of the previous section, which does not require any {\em a priori} assumptions about gaussian-extremisability or even finiteness of Brascamp--Lieb constants, and which also yields optimal bounds in terms of dimension for some of the multilinear Kakeya inequalities see Corollary~\ref{cor:MKdim_indep}. This simplification is partly explained by the fact that we are working essentially in the setting of Corollary~\ref{cor:suboptMK}, in which the base case is that of the standard orthonormal basis of $\mathbb{R}^n$. 

Although the argument works equally well with the gaussian
measure as the target measure, transporting to the uniform
probability measure on the Euclidean ball improves the
constant in the determinant-weighted inequalities derived below.

\medskip
\noindent
Recall that $G_{n,k_j}$ is the Grassmannian of all $k_j$-planes in $\mathbb{R}^n$. Let $T$ be a 
cylinder of the form
\[
T=S_T+E(T)
\]
where $E(T)\in G_{n,k_j}$ and $S_T \subseteq E(T)^\perp$ with $|S_T|_{n-k_j} \leq 1$.    

\medskip
\noindent
For $1 \leq j \leq m$, let $1\leq k_j\leq n-1$ and $0<p_j\leq1$ satisfy the scaling condition
\[
\sum_{j=1}^m p_j(n-k_j)=n,
\]
and set $q=\sum_{j=1}^m p_j \geq 1$.
(Note that when $p_j = 1/(m-1)$ for all $j$, the scaling condition reduces to $\sum_{j=1}^m k_j=n$.)  We denote by $\operatorname{BL}(T_1,\dots,T_m)$
the Brascamp--Lieb constant associated to the orthogonal
projections onto $E(T_j)^\perp$ and the exponents $p_j$. For given $\{E(T_j)\}$ this constant may or may not be finite.

\medskip
\noindent
In everything that follows, matters will remain unchanged if we make the more general assumption that $S(T)$ corresponds to a probability measure supported in $E(T)^\perp$, rather than simply being given by a unit-volume set. The main difference is that in Theorem~\ref{theorem:MKSect3} and thereafter, the cylinders will become generalised cylinders with cross-sectional probability densities. This set-up thus includes cases when the probability measure is a Dirac delta, in which case the ``cylinder'' will be simply a $k_j$-plane. We leave the details to the reader.

Before we begin, we state another lemma which we prove in the appendix.

\begin{lemma}\label{lemma:det_again}
Let $S_j$ denote the orthogonal projection onto
$E(T_j)^\perp$. Then for every
positive-definite $A:\R^n\to\R^n$ we have
\begin{equation}\label{eq:BL_det}
\det A
\leq
\operatorname{BL}(T_1,\dots,T_m)^2
\prod_{j=1}^m
(\det(S_jAS_j^\ast))^{p_j}
\end{equation}
and
\begin{equation}\label{eq:BL_det_restriction}
(\det A)^{q-1}
\leq
\operatorname{BL}(T_1,\dots,T_m)^2
\prod_{j=1}^m
(\det(A|_{E(T_j)}))^{p_j}.
\end{equation}
\end{lemma}

With this in place we are ready to state the main factorisation theorem for multilinear Kakeya--Brascamp--Lieb. We use the notation $ A\preceq B$ to denote nonnegative-definiteness of $B-A$, and $P_W$ denotes projection onto a subspace $W$. 
\begin{theorem}[Factorisation for multilinear Kakeya--Brascamp--Lieb]\label{theorem:KBL_fact}
Let $n\geq2$ and let $\mathcal T_1,\dots,\mathcal T_m$
be finite families of cylinders in $\R^n$, with $E(T_j) \in G(n,k_j)$ for all $T_j\in \mathcal{T}_j$.  Assume that for some $\beta\geq1$ and some exponents $p_j>0$ we have
\begin{equation}\label{eq:pos_def}
\sum_{j=1}^m p_jP_{E(T_j)}
\preceq\beta(q-1)I_n
\end{equation}
for every $(T_1, \dots , T_m)\in \prod_{j=1}^m\mathcal T_j$. Suppose that\footnote{The symbol $M$ is now used for what was $G$ in Section~\ref{sec:BL}. We no longer need to consider the matrices labelled $M$ from there.} $M\in L^{q/(q-1)}$ is smooth,
strictly positive and rapidly decreasing with
$\|M\|_{L^{q/(q-1)}}=1$.
Let $\Phi$ be the optimal mass transport potential
such that
\[
\det D^2\Phi(x)=|B_2^n|M(x)^{q/(q-1)},
\qquad
|\nabla\Phi(x)|\leq1,\ \ \mbox{ a.e. }
\]
For each $T\in\bigcup_{j=1}^m\mathcal T_j$, set
\[
g_T(x):=
r_T(P_{E(T)}\nabla\Phi(x))
\det(D^2\Phi(x)|_{E(T)}),
\]
where, for $T \in \mathcal{T}_j$ and $y\in E(T)$, 
\[
r_T(y):=\frac{1}{|B_2^{k_j}|}\1_{\{|y|\leq1\}}(y) \; \mbox{ or } \; r_T(y):=
\left(\frac{n}{2\pi\beta}\right)^{k_j/2}
\exp\left(-\frac{n|y|^2}{2\beta}\right),
\]
according to which of the two terms in the minimum
below is smaller, with the same choice for all $T \in \bigcup_{j=1}^m\mathcal T_j$.

\medskip
\noindent
Then, for every $(T_1, \dots , T_m)\in \prod_{j=1}^m\mathcal T_j$, we have
\begin{equation}\label{eq:KBL_fact}
M(x)\operatorname{BL}(T_1,\dots,T_m)^{-2/q}
\leq
C_{n,\beta}^{1/q}
\prod_{j=1}^m g_{T_j}(x)^{p_j/q}
\ \ {\mbox a.e.},
\end{equation}
where
\[
C_{n,\beta}
=
\frac{1}{|B_2^n|^{q-1}}
\min\left\{
\prod_{j=1}^m|B_2^{k_j}|^{p_j},
\left(\frac{2\pi e\beta}{n}\right)^{\frac{n(q-1)}2}
\right\}.
\]
Moreover, for all $T\in\bigcup_{j=1}^m\mathcal T_j$ and all nonnegative
test functions $\psi:E(T)^\perp\to\R$,
\begin{equation}\label{eq:KBL_int}
\int_{\R^n}
g_T(x)\psi(P_{E(T)^\perp}x)\,{\rm d}x
\leq
\int_{E(T)^\perp}\psi.
\end{equation}
Here we suppress the dependence of $C_{n,\beta}$ on
the dimensions $k_j$ and the exponents $p_j$.
\end{theorem}

We believe that general form of the  multilinear Kakeya--Brascamp--Lieb theorem which is dual to this factorisation statement is the one formulated by Zorin-Kranich \cite{Z-K} in terms of Fremlin projective tensor products. Below in Theorem~\ref{theorem:MKSect3} we record some more easily-digestible multilinear Kakeya--Brascamp--Lieb-type consequences.

\begin{proof}
In order to prove \eqref{eq:KBL_fact} we may assume that
$\operatorname{BL}(T_1,\dots,T_m)<\infty$. By \eqref{eq:BL_det_restriction}
and the Monge--Amp\`ere equation we have
\[
|B_2^n|^{q-1}M(x)^q
\operatorname{BL}(T_1,\dots,T_m)^{-2}
\leq
\prod_{j=1}^m
(\det(D^2\Phi(x)|_{E(T_j)}))^{p_j}.
\]
Suppose that for some $c$ the densities $r_T$ defined on $E(T)$ satisfy
\[
\prod_{j=1}^m
r_{T_j}(P_{E(T_j)}y)^{p_j}\geq c^{-q}
\]
for every $y\in B_2^n$ and every $(T_1, \dots , T_m)\in \prod_{j=1}^m\mathcal T_j$.
Then
\[
M(x)^q\operatorname{BL}(T_1,\dots,T_m)^{-2}
\leq
\frac{c^q}{|B_2^n|^{q-1}}
\prod_{j=1}^m g_{T_j}(x)^{p_j}.
\]

\noindent
For $T \in \mathcal{T}_j$ and \(y\in E(T)\), taking
\[
r_T(y)=\frac{1}{|B_2^{k_j}|}\1_{\{|y|\leq1\}}(y)
\]
we may take
\[
c^q=\prod_{j=1}^m|B_2^{k_j}|^{p_j}.
\]
Alternatively, taking
\[
r_T(y)=
\left(\frac{n}{2\pi\beta}\right)^{k_j/2}
\exp\left(-\frac{n|y|^2}{2\beta}\right),
\qquad y\in E(T),
\]
and using the assumption
\[
\sum_{j=1}^m p_j|P_{E(T_j)}y|^2
\leq\beta(q-1)|y|^2\leq\beta(q-1),
\]
together with the identity
$\sum_{j=1}^m p_jk_j=n(q-1)$, we obtain
\[
\prod_{j=1}^m r_{T_j}(P_{E(T_j)}y)^{p_j}
\geq
\left(\frac{n}{2\pi e\beta}\right)^{\frac{n(q-1)}2}.
\]
Hence we may also take
\[
c^q=
\left(\frac{2\pi e\beta}{n}\right)^{\frac{n(q-1)}2}.
\]
Choosing the better of the two bounds gives
\eqref{eq:KBL_fact}.

\medskip
\noindent
It remains to verify \eqref{eq:KBL_int}.
For \(y\in E(T)\), the convexity of $\Phi$ implies that the map
\[
y\mapsto P_{E(T)}\nabla\Phi(z+y)
\]
is the gradient of a convex function on $E(T)$.
Since $D^2\Phi$ is positive-definite a.e., for almost
every $z\in E(T)^\perp$ this map has positive-definite
derivative a.e. and is injective on the set where
its derivative is positive-definite.
Therefore, by the change of variables formula, for almost
every $z\in E(T)^\perp$
\[
\int_{E(T)}g_T(z+y)\,{\rm d}y
\leq\int_{E(T)}r_T(y)\,{\rm d}y=1.
\]
Hence, for all nonnegative test functions
$\psi:E(T)^\perp\to\R$,
\[
\begin{aligned}
\int_{\R^n}
g_T(x)\psi(P_{E(T)^\perp}x)\,{\rm d}x
&=
\int_{E(T)^\perp}\psi(z)
\int_{E(T)}g_T(z+y)\,{\rm d}y\,{\rm d}z\\
&\leq
\int_{E(T)^\perp}\psi(z)\,{\rm d}z.
\end{aligned}
\]
This completes the proof.
\end{proof}

\medskip
\noindent
Under various additional hypotheses in 
the setting of Theorem~\ref{theorem:KBL_fact}, we may easily deduce multilinear Kakeya-Brascamp--Lieb-type consequences using duality and H\"older's inequality. 

\medskip
\noindent
Firstly, assuming that $\operatorname{BL}(T_1,\dots,T_m)\leq B
$ for every $(T_1, \dots , T_m)\in \prod_{j=1}^m\mathcal T_j$ allows us to make a good choice of $\beta$ in inequality \eqref{eq:pos_def}:

\begin{lemma}
Suppose that $ \operatorname{BL}(T_1,\dots,T_m)\leq B$ for every $(T_1, \dots , T_m)\in \prod_{j=1}^m\mathcal T_j$. Then we have
\[
\sum_{j=1}^m p_jP_{E(T_j)}
\preceq\beta(q-1)I_n
\]
where $\beta\geq1$ is the
unique solution of
\begin{equation}\label{eq:beta_BL}
\beta e^{1-\beta}=B^{-2/(q-1)}.
\end{equation}
\end{lemma}
\begin{proof}
We will use \eqref{eq:BL_det_restriction} for $A=I_n-sv\otimes v$, $|v|=1$ and $0<s<1$ to get
\[
(1-s)^{q-1}
\leq B^2
\prod_{j=1}^m(1-s|P_{E(T_j)}v|^2)^{p_j}.
\]
Taking logarithms and using $\log(1-u)\leq-u$, we have
\[
s\sum_{j=1}^m p_j|P_{E(T_j)}v|^2
\leq 2\log B-(q-1)\log(1-s).
\]
Optimisation over $0<s<1$ gives
\[
\sum_{j=1}^m p_jP_{E(T_j)}
\preceq\beta(q-1)I_n,
\]
where $\beta$ satisfies \eqref{eq:beta_BL}.
\end{proof}

Part (ii) of the theorem below has a precedent in Zhang's work in \cite{Zhang}, Theorem~8.1, in which the BL constants appear inside the sum on the left-hand side, but with the correct exponent $-1/p$. Zhang uses algebraic-topological methods.
\begin{theorem}[Multilinear Kakeya--Brascamp--Lieb]\label{theorem:MKSect3}
We keep the same set-up as in Theorem~\ref{theorem:KBL_fact}, with $C_{n,\beta}$ as defined there.
\begin{itemize}
\item[(i)]
Assume that 
\begin{equation}\label{eq:bdd_BL}
\operatorname{BL}(T_1,\dots,T_m)\leq B
\end{equation}
for every $(T_1, \dots , T_m)\in \prod_{j=1}^m\mathcal T_j$. Then, for all $a_T\geq0$,
\[
\int_{\R^n}
\prod_{j=1}^m
\left(\sum_{T\in\mathcal T_j}a_T\1_T(x)\right)^{p_j}{\rm d}x
\leq B^2C_{n,\beta}
\prod_{j=1}^m
\left(\sum_{T\in\mathcal T_j}a_T\right)^{p_j},
\]
where $C_{n,\beta}$ is as above, with $\beta$ as in \eqref{eq:beta_BL}.
\medskip
\item[(ii)]
Remove assumption \eqref{eq:bdd_BL}, but instead assume that $p_1=\cdots=p_m=p$. Then we have for all $a_{T_j} \geq 0$,
\[
\int_{\R^n}
\left(
\sum_{T_1\in\mathcal T_1,\dots,T_m\in\mathcal T_m}
\operatorname{BL}(T_1,\dots,T_m)^{-2/p}
\prod_{j=1}^m a_{T_j}\1_{T_j}(x)
\right)^p {\rm d}x
\leq C_{n,\beta}
\prod_{j=1}^m
\left(\sum_{T\in\mathcal T_j}a_T\right)^p.
\]

\end{itemize}
\end{theorem}

\begin{proof}
For item (i)  set
\[
H(x):=B^{-2/q}
\prod_{j=1}^m
\left(\sum_{T\in\mathcal T_j}a_T\1_T(x)\right)^{p_j/q},
\]
and for item (ii) we
instead set
\[
H(x):=
\left(
\sum_{T_1\in\mathcal T_1,\dots,T_m\in\mathcal T_m}
\operatorname{BL}(T_1,\dots,T_m)^{-2/p}
\prod_{j=1}^m a_{T_j}\1_{T_j}(x)
\right)^{1/m}.
\]
In either case, by $L^q$--$L^{q/(q-1)}$ duality, it
suffices to estimate $\int_{\R^n}MH$ for every
nonnegative $M$ with $\|M\|_{L^{q/(q-1)}}=1$.
By approximation, we may assume that $M$ is smooth,
strictly positive and rapidly decreasing.
Let $g_T$ be as in Theorem~\ref{theorem:KBL_fact}.

\medskip
\noindent 
(i) We have, using \eqref{eq:KBL_fact} and then H\"older's inequality,
\[ \int MH = \int  \prod_{j=1}^m
\left(\sum_{T\in\mathcal T_j}a_T\1_T(x)\right)^{p_j/q}  B^{-2/q} M(x) {\rm d}x\]
\[\leq C_{n,\beta}^{1/q} \int  \prod_{j=1}^m
\left(\sum_{T\in\mathcal T_j}a_T\1_T(x)\right)^{p_j/q} \prod_{j=1}^m g_{T_j}(x)^{p_j/q} {\rm d}x\]
\[ =  C_{n,\beta}^{1/q} \int  \prod_{j=1}^m
\left(\sum_{T\in\mathcal T_j}a_T\1_T(x)  g_{T_j}(x) \right)^{p_j/q}  {\rm d}x\]
\[ \leq   C_{n,\beta}^{1/q} \prod_{j=1}^m 
\left(\int\sum_{T\in\mathcal T_j}a_T\1_T(x)  g_{T_j}(x) {\rm d}x\right)^{p_j/q}.\]
Now for each $j$ we have by \eqref{eq:KBL_int} 
\[ \int\sum_{T\in\mathcal T_j}a_T\1_T(x)  g_{T_j}(x) {\rm d}x \leq  \sum_{T\in\mathcal T_j}a_T.\]
Taking the sup over $M$ and taking suitable roots we obtain what we wanted.

\medskip
(ii) The argument is almost exactly the same. Noting that $q=mp$, we have, using \eqref{eq:KBL_fact},
\[ \int MH = \int \left(
\sum_{T_1\in\mathcal T_1,\dots,T_m\in\mathcal T_m}
\operatorname{BL}(T_1,\dots,T_m)^{-2/p}
\prod_{j=1}^m a_{T_j}\1_{T_j}(x)
\right)^{1/m}  M(x) {\rm d}x\]
\[ = \int \left(
\sum_{T_1\in\mathcal T_1,\dots,T_m\in\mathcal T_m}
\operatorname{BL}(T_1,\dots,T_m)^{-2/p}M(x)^m
\prod_{j=1}^m a_{T_j}\1_{T_j}(x)
\right)^{1/m} {\rm d}x\]
\[ \leq  C_{n,\beta}^{1/q} \int  \prod_{j=1}^m
\left(\sum_{T\in\mathcal T_j}a_T\1_T(x)  g_{T_j}(x) \right)^{p_j/q}  {\rm d}x.\]
We now proceed as in (i) to finish the proof.
\end{proof}

Specialising to the case of tubes, where $m=n$, $k_j=1$, $p_j=1/(n-1)$ for all $j$ and $q = n/(n-1)$, and recalling that we have $\operatorname{BL}(T_1,\dots,T_n)
=
|\det(e(T_1),\dots,e(T_n))|^{-\frac1{n-1}} = |e(T_1) \wedge \dots \wedge e(T_n)|^{-1/(n-1)}$ as in Section~\ref{sec:AILW}, we have, directly from item (ii) of Theorem~\ref{theorem:MKSect3}, the first statements of the following result:

\begin{corollary}[Dimensionally sharp endpoint multilinear Kakeya]\label{cor:MKdim_indep}
Let $n\geq2$, and let $\mathcal T_1,\dots,\mathcal T_n$
be finite families of tubes in $\R^n$. Write each tube as
\[
T=S_T+\R e(T),
\]
where $e(T)\in\Sph^{n-1}$, $S_T\subseteq e(T)^\perp$
and $|S_T|_{n-1}\leq1$.
Assume that for some $\beta\geq1$
\[
\sum_{j=1}^n e(T_j)\otimes e(T_j)\preceq\beta I_n
\]
for every $(T_1, \dots , T_n)\in \prod_{j=1}^n\mathcal T_j$. Then, for all $a_T\geq0$ we have
\[
\int_{\R^n}
\left(
\sum_{T_1\in\mathcal T_1,\dots,T_n\in\mathcal T_n}
|\det(e(T_1),\dots,e(T_n))|^2
\prod_{j=1}^n a_{T_j}\1_{T_j}(x)
\right)^{\frac{1}{n-1}}{ \rm d}x
\leq C_{n,\beta}
\prod_{j=1}^n
\left(\sum_{T\in\mathcal T_j}a_T\right)^{\frac{1}{n-1}},
\]
where
\[
C_{n,\beta}
=
\frac{1}{|B_2^n|^{\frac{1}{n-1}}}
\min\left\{
2,\sqrt{\frac{2\pi e\beta}{n}}
\right\}^{\frac{n}{n-1}}.
\]
In particular, since one may always take $\beta=n$,
the inequality holds without any additional assumption
with constant
\[
\left(\frac{2^n}{|B_2^n|}\right)^{\frac{1}{n-1}}\sim \sqrt{n},
\]
which is sharp as the bush example shows.
\end{corollary}

\begin{proof}
In order to show that the dimensional dependence is optimal, we consider the classical bush example.
For each $\omega\in\Sph^{n-1}$ let
\[
T_\omega=S_\omega+\R\omega,
\qquad S_\omega=rB_2^n\cap\omega^\perp,
\]
where $r$ is chosen so that $|B_2^{n-1}|r^{n-1}=1$.
We take $f_j(\omega,z)=\1_{S_\omega}(z)$ for every $j$,
and let $\sigma$ be the normalised spherical measure.
In particular, $\int f_j=1$.
Define
\[
Q(x):=\int_{\Sph^{n-1}}\1_{T_\omega}(x)
\,\omega\otimes\omega\,{\rm d}\sigma(\omega).
\]
By the mixed discriminant identity in \cite{BCM} we have
\[
\int_{(\Sph^{n-1})^n}
|\omega_1\wedge\cdots\wedge\omega_n|^2
\prod_{j=1}^n\1_{T_{\omega_j}}(x)
\,{\rm d}\sigma(\omega_1)\cdots{\rm d}\sigma(\omega_n)
=n!\det Q(x).
\]
To this end, we will show that
\[
\int_{\R^n}(n!\det Q(x))^{\frac1{n-1}}\,{\rm d}x
\gtrsim\sqrt n.
\]
By rotational invariance it suffices to consider $x=Re_1$ with $R>r$. If  $s=r/R$, the matrix $Q(x)$ has one eigenvalue equal to 
\[
a=\frac{2}{n|B_2^n|}
\int_{sB_2^{n-1}}\sqrt{1-|z|^2}\,{\rm d}z
\]
and $n-1$ equal eigenvalues equal to 
\[
b=\frac{2}{n|B_2^n|}
\int_{sB_2^{n-1}}\frac{z_1^2}{\sqrt{1-|z|^2}}
\,{\rm d}z.
\]
Therefore,
\[
a\geq\frac{2|B_2^{n-1}|}{n|B_2^n|}
s^{n-1}\sqrt{1-s^2}
\qquad\mbox{and}\qquad
b\geq\frac{2|B_2^{n-1}|}{n(n+1)|B_2^n|}s^{n+1}.
\]
Since $\det Q(x)=ab^{n-1}$, integrating in polar
coordinates and making the change of variables $s=r/R$,
we obtain
\[
\begin{aligned}
\int_{\R^n}(n!\det Q(x))^{\frac1{n-1}}\,{\rm d}x
&\geq
\frac{((n-1)!)^{\frac1{n-1}}}{n+1}
\left(\frac{2^n}{|B_2^n|}\right)^{\frac1{n-1}}
\int_0^1s(1-s^2)^{\frac1{2(n-1)}}\,{\rm d}s\\
&=
\frac{n-1}{2n-1}
\frac{((n-1)!)^{\frac1{n-1}}}{n+1}
\left(\frac{2^n}{|B_2^n|}\right)^{\frac1{n-1}}\sim \sqrt{n}.
\end{aligned}
\]
This shows that the order $\sqrt n$ of our upper bound
is optimal.
\end{proof}

\section{Curved Kakeya--Brascamp--Lieb}\label{sec:curved}
The optimal transport approach developed above is not
restricted to straight cylinders. The same factorisation
argument extends to curved cylinders defined by $C^2$
maps satisfying suitable Brascamp--Lieb conditions on
their differentials. The analogue of the cylinder
estimate follows by rescaling and covering from the
marginal estimate established in the proof of the
nonlinear Brascamp--Lieb inequality.

For the weighted curved Kakeya--Brascamp--Lieb inequality,
the uniform bound on the Brascamp--Lieb constants can be
replaced by the weaker assumption that each differential
can be completed to a Brascamp--Lieb datum with uniformly
bounded constant. In the case of curves, we also show
that the exponent $2$ of the wedge product is optimal
under this weaker assumption.

The study of nonlinear Brascamp--Lieb inequalities goes back
to the work of Bennett, Carbery and Wright \cite{BCW05},
who established a nonlinear version of the Loomis--Whitney
inequality, motivated by applications to Fourier restriction.
This was subsequently extended by Bennett and Bez
\cite{BB10} to more general Brascamp--Lieb data, while
Bennett, Bez, Flock and Lee \cite{MR3783217} obtained results
for general data with a Sobolev loss.
The local nonlinear Brascamp--Lieb inequality with
essentially optimal constant was established first for
simple data in \cite{BBBF18} and subsequently in full
generality by Bennett, Bez, Buschenhenke, Cowling and
Flock \cite{MR4173156}, using induction on scales.

In a related direction, the endpoint perturbed
Brascamp--Lieb inequalities of Zhang \cite{Zhang}
were extended by Zorin-Kranich \cite{Z-K}, whose results
were subsequently used by Duncan \cite{Duncan21} to
establish global affine-invariant nonlinear
Brascamp--Lieb inequalities under algebraic assumptions.
Further developments include the nonlinear heat-flow
approach of Duncan \cite{Duncan25} and the curved
multilinear Kakeya estimates of Tao \cite{tao2019}, where the question of endpoint bounds was raised.
Very recently, endpoint curved Kakeya--Brascamp--Lieb
inequalities for families of $C^{1,1}$ submersions
using optimal transport were established in \cite{he2026endpointcurvedkakeyabrascampliebinequalities}.

\subsection{Nonlinear Brascamp--Lieb inequalities} \label{sec:NLBL}
Next we turn to the nonlinear Brascamp--Lieb inequalities studied by Bennett et al \cite{MR4173156}. While the abstract factorisation statement in the following theorem follows from their work together with \cite{CHV1}, the point is that we can construct it in terms of the optimal mass transport map, and this turns out to be very useful for establishing subsequent multilinear Kakeya inequalities.

\begin{theorem}[Factorisation for the nonlinear Brascamp--Lieb inequality]
\label{theorem:nonlinear_BL_fact}
Let $H,H_j,B_j,p_j,q$ and $K$ be as in 
Theorem~\ref{theorem:main_BL}.
Let $V\subseteq H$ be open and $x_0\in V$.
For every $\varepsilon>0$ and $A>0$, there exist
$\delta>0$ and a neighbourhood $U\subseteq V$ of $x_0$
with the following property.

Suppose that $\phi_j:V\to H_j$, $j=1,\ldots,m$,
are $C^2$ maps satisfying
\[
\|D\phi_j(x_0)-B_j\|\leq\delta,
\qquad
\|D^2\phi_j\|_\infty\leq A.
\]
Then, for every nonnegative $G\in L^{q'}(H)$ with
$\|G\|_{q'}=1$, there exist nonnegative functions
$g_j:U\to\R$ such that
\begin{equation}\label{eq:nonlinear_BL_fact}
G(x)\leq ((1+\varepsilon)K)^{1/q}
\prod_{j=1}^m g_j(x)^{p_j/q}
\quad \mbox{a.e. in }U
\end{equation}
and, for all $j$ and all nonnegative test functions
$\psi:H_j\to\R$,
\begin{equation}\label{eq:nonlinear_BL_int}
\int_U g_j(x)\psi(\phi_j(x))\,{\rm d}x
\leq \int_{H_j}\psi.
\end{equation}
Moreover, each $g_j$ depends only on $G$, $\phi_j$
and the fixed data, independently of the choice of
the remaining maps, and can be chosen measurably
for measurable families of maps.
\end{theorem}

\begin{proof}
As in the linear case, we apply the appropriate linear
changes of variables in $H$ and $H_j$ to assume
that $M=I_H$, $A_j=I_{H_j}$ and that the reference
linear maps $T_j$ are the orthogonal projections
onto $E_j$.
	Let $S_j$ denote the orthogonal projection onto
	$E_j^\perp$, and let $q=\sum_{j=1}^m p_j$.
Then
	\[
	\sum_{j=1}^m p_jT_j^\ast T_j=I_H
	\quad\mbox{and}\quad
	\sum_{j=1}^m p_jS_j^\ast S_j=(q-1)I_H.
	\]
	The case $q=1$ follows directly from H\"older's inequality
	and the change of variables formula, so we may assume
	that $q>1$.
	
	By a translation and a dilation, we may further assume
	that the $\phi_j$'s are defined say on $B(0,4)$,
	that $\phi_j(0)=0$, and that
	\[
	\|D\phi_j-T_j\|_\infty,\quad
	\|D^2\phi_j\|_\infty\leq\delta,
	\]
	where $\delta>0$ may be taken arbitrarily small.
We will prove that $U=B(0,1/2)$ works.
	
	Given a nonnegative $G\in L^{q'}$ with $\|G\|_{q'}=1$,
	let $\Psi$ be the optimal mass transport potential
	transporting $G^{q'}\,{\rm d}x$ to the measure
	\[
	\frac{1}{Z_R}e^{-\pi|y|^2}\1_{B(0,R)}(y)\,{\rm d}y,
	\]
	where
	\[
	Z_R=\int_{B(0,R)}e^{-\pi|y|^2}\,{\rm d}y.
	\]
By the Monge--Amp\`ere equation we have
	\[
	G(x)^{q'}=
	\frac{1}{Z_R}e^{-\pi|\nabla\Psi(x)|^2}
	\det{\rm Hess}\,\Psi(x),
	\qquad
	|\nabla\Psi(x)|\leq R, \ \ a.e.
	\]
We seek nonnegative functions $g_j$ satisfying
	\begin{equation}\label{eq:nonlinear_BL_fact}
		G(x)^q\leq
		(1+\varepsilon)\prod_{j=1}^m g_j(x)^{p_j}
		\quad\mbox{for a.e. }x\in U,
	\end{equation}
	and for all nonnegative test functions
	$\psi:E_j\to\R$,
	\begin{equation}\label{eq:nonlinear_BL_int}
		\int_U g_j(x)\psi(\phi_j(x))\,{\rm d}x
		\leq\int_{E_j}\psi.
	\end{equation}
	
	In order to reduce \eqref{eq:nonlinear_BL_int} to the
	corresponding estimate in the linear case, we make the
	change of variables
	\[
	y=\Theta_j(x):=\phi_j(x)+S_jx,
	\]
	so that $T_jy=\phi_j(x)$.
	Since $\Theta_j(0)=0$ and
	$\|D\Theta_j-I_H\|_\infty\leq\delta$,
	for sufficiently small $\delta$ the map $\Theta_j$
	is injective on $B(0,4)$, its image contains $B(0,2)$
	and $\Theta_j(U)\subseteq B(0,1)$.
	
	This suggests considering the potential
	$\Psi\circ\Theta_j^{-1}$ in the new variables.
	To ensure convexity we set
	\[
	\Phi(x)=\Psi(x)+CR\delta|x|^2,
	\]
	where $C$ is a sufficiently large constant. Finally, 
	in analogy with the linear case, define
	\[
		g_j(x)=|\det D\Theta_j(x)|
		e^{-\pi|S_j\nabla(\Phi\circ\Theta_j^{-1})
			(\Theta_j(x))|^2}\\
		\times\det\nolimits_{E_j^\perp}
		\big(S_j\,{\rm Hess}(\Phi\circ\Theta_j^{-1})
		(\Theta_j(x))S_j^\ast\big).
	\]
	We first establish the factorisation inequality
	\eqref{eq:nonlinear_BL_fact} and then verify
	\eqref{eq:nonlinear_BL_int}.
	
	\medskip
	\noindent
	{\em The factorisation inequality.}
	By the assumptions on $\phi_j$, we have
	\[
	\|D\Theta_j^{-1}-I_H\|_\infty,\quad
	\|D^2\Theta_j^{-1}\|_\infty\leq C_0\delta
	\]
	on $B(0,2)$.
	Moreover, $|\nabla\Phi|\leq 2R$ for sufficiently small
	$\delta$.
	
	By the chain rule, with $y=\Theta_j(x)$, we have
	\[
		D^2(\Phi\circ\Theta_j^{-1})(y)[v,v]
		=
		D^2\Phi(x)[D\Theta_j^{-1}(y)v,
		D\Theta_j^{-1}(y)v]\\
		+
		\langle\nabla\Phi(x),
		D^2\Theta_j^{-1}(y)[v,v]\rangle.
	\]
	Since $D^2\Phi=D^2\Psi+2CR\delta I_H$ and
	$|D\Theta_j^{-1}(y)v|\geq |v|/2$, we obtain
	\[
		D^2(\Phi\circ\Theta_j^{-1})(y)[v,v]
		\geq
		D^2\Psi(x)[D\Theta_j^{-1}(y)v,
		D\Theta_j^{-1}(y)v]
		+
		\left(\frac{C}{2}-2C_0\right)R\delta|v|^2.
	\]
	Hence, taking $C$ sufficiently large, we have
	\[
	{\rm Hess}(\Phi\circ\Theta_j^{-1})(\Theta_j(x))
	\succeq
	(D\Theta_j^{-1})^\ast
	{\rm Hess}\,\Psi(x)D\Theta_j^{-1}
	+R\delta I_H.
	\]
	In particular, $\Phi\circ\Theta_j^{-1}$ is strictly convex
	on $B(0,2)$.
	
	Since $D\Theta_j^{-1}(\Theta_j(x))$ maps $E_j^\perp$
	onto $\ker D\phi_j(x)$ and is close to the identity,
	it follows that
	\[
\det\nolimits_{E_j^\perp}
		\big(S_j\,{\rm Hess}(\Phi\circ\Theta_j^{-1})
		(\Theta_j(x))S_j^\ast\big)
		\geq
		(1-O(\delta))
		\det\nolimits_{\ker D\phi_j(x)}
		({\rm Hess}\,\Psi(x)|_{\ker D\phi_j(x)}).
	\]
	Now, by \eqref{eq:BL_det_restriction} and the continuity
	of the Brascamp--Lieb constant, see \cite{MR3783217}, applied to the
	orthogonal projections onto $(\ker D\phi_j(x))^\perp$,
	we obtain
	\[
\prod_{j=1}^m
		\det\nolimits_{E_j^\perp}
		\big(S_j\,{\rm Hess}(\Phi\circ\Theta_j^{-1})
		(\Theta_j(x))S_j^\ast\big)^{p_j}\\
	\geq
		(1-o(1))(\det{\rm Hess}\,\Psi(x))^{q-1},
		\]
	where $o(1)\to0$ as $\delta\to0$, uniformly in $x$ and $G$.
	
	Moreover, since
	\[
	\nabla(\Phi\circ\Theta_j^{-1})(\Theta_j(x))
	=
	(D\Theta_j^{-1}(\Theta_j(x)))^\ast
	(\nabla\Psi(x)+2CR\delta x),
	\]
	we have
	\[
	|\nabla(\Phi\circ\Theta_j^{-1})(\Theta_j(x))
	-\nabla\Psi(x)|=O(R\delta).
	\]
	Consequently,
	\[
\sum_{j=1}^m p_j
		|S_j\nabla(\Phi\circ\Theta_j^{-1})
		(\Theta_j(x))|^2
	\leq
		\sum_{j=1}^m p_j|S_j\nabla\Psi(x)|^2+O(R^2\delta)
		=
		(q-1)|\nabla\Psi(x)|^2+O(R^2\delta).
	\]
	Using the fact that
	$|\det D\Theta_j(x)|=1+O(\delta)$, we obtain
	\[
		\prod_{j=1}^m g_j(x)^{p_j}
		\geq
		(1-o(1))
		e^{-\pi(q-1)|\nabla\Psi(x)|^2}
		(\det{\rm Hess}\,\Psi(x))^{q-1}
		=(1-o(1))Z_R^{q-1}G(x)^q.
	\]
	Here $R$ is fixed and $o(1)\to0$ as $\delta\to0$.
	Since $Z_R\to1$ as $R\to\infty$, taking first $R$
	sufficiently large and then $\delta$ sufficiently small
	gives \eqref{eq:nonlinear_BL_fact}.
	
	\medskip
	\noindent
	{\em The marginal estimate.}
	It remains to show that
	\[
	\int_U g_j(x)\psi(\phi_j(x))\,{\rm d}x
	\leq\int_{E_j}\psi.
	\]
	Making the change of variables $y=\Theta_j(x)$
	and using the fact that $T_jy=\phi_j(x)$, we have
	\[
\int_U g_j(x)\psi(\phi_j(x))\,{\rm d}x
		=
		\int_{\Theta_j(U)}
		e^{-\pi|S_j\nabla(\Phi\circ\Theta_j^{-1})(y)|^2}
		\times
		\det\nolimits_{E_j^\perp}
		\big(S_j\,{\rm Hess}(\Phi\circ\Theta_j^{-1})(y)S_j^\ast\big)
		\psi(T_jy)\,{\rm d}y.
	\]
	If $y=\xi+\eta$, with $\xi\in E_j$ and
	$\eta\in E_j^\perp$, we apply Fubini's theorem and
	it suffices to show that
	\[
		\int_{\{\eta\in E_j^\perp:\,\xi+\eta\in\Theta_j(U)\}}
		e^{-\pi|S_j\nabla(\Phi\circ\Theta_j^{-1})(\xi+\eta)|^2}
	\times
		\det\nolimits_{E_j^\perp}
		\big(S_j\,{\rm Hess}(\Phi\circ\Theta_j^{-1})
		(\xi+\eta)S_j^\ast\big)\,{\rm d}\eta
		\leq 1,
	\]
for each fixed
	$\xi\in E_j$. Moreover, since $\Phi\circ\Theta_j^{-1}$ is strictly
	convex on $B(0,2)$, the map
	\[
	\eta\longmapsto
	S_j\nabla(\Phi\circ\Theta_j^{-1})(\xi+\eta)
	\]
	is injective on the convex set
	\[
	\{\eta\in E_j^\perp:\xi+\eta\in B(0,2)\}
	\]
and its Jacobian determinant is
	\[
	\det\nolimits_{E_j^\perp}
	\big(S_j\,{\rm Hess}(\Phi\circ\Theta_j^{-1})
	(\xi+\eta)S_j^\ast\big).
	\]
By the change of variables, the integral
	above is bounded by
	\[
	\int_{E_j^\perp}e^{-\pi|z|^2}\,{\rm d}z=1.
	\]
	This proves \eqref{eq:nonlinear_BL_int}.
	
	The preceding calculations may be justified by first
	mollifying the convex potential $\Psi$ (which preservs 	the bound on its gradient) and passing to the
	limit almost everywhere in the factorisation inequality.
For the marginal estimate we can use Fatou's lemma.
\end{proof}
The next result essentially represents a generalisation of Theorem~1.1 in \cite{MR4173156} to the multilinear {\em Kakeya} setting. It uses very different methods from those in \cite{MR4173156}.

\begin{corollary}[Perturbative nonlinear Brascamp--Lieb]
\label{cor:perturbative_BL}
We take the same set-up as in Theorem~\ref{theorem:nonlinear_BL_fact}, and let $\delta$ and $U$ be as in its conclusion.
For each $j=1,\ldots,m$, let $(\Omega_j,\mu_j)$ be a
$\sigma$-finite measure space and let $\phi_{j,\omega}:V\to H_j$
be a family of $C^2$ maps which is measurable in $\omega \in \Omega_j$ satisfying
\[
\|D\phi_{j,\omega}(x_0)-B_j\|\leq\delta,
\qquad
\|D^2\phi_{j,\omega}\|_\infty\leq A
\]
for all $j$ and almost all $\omega \in \Omega_j$. Then, for every measurable family of nonnegative
integrable functions $f_{j,\omega}:H_j\to\R$,
\[
\int_U\prod_{j=1}^m
\left(
\int_{\Omega_j}f_{j,\omega}(\phi_{j,\omega}(x))
\,{\rm d}\mu_j(\omega)
\right)^{p_j}{\rm d}x
\leq
(1+\varepsilon)K
\prod_{j=1}^m
\left(
\int_{\Omega_j}\left[\int_{H_j}f_{j,\omega}\right]
\,{\rm d}\mu_j(\omega)
\right)^{p_j}.
\]
\end{corollary}

\begin{proof}
Set
\[
F_j(x)=\int_{\Omega_j}
f_{j,\omega}(\phi_{j,\omega}(x))\,{\rm d}\mu_j(\omega).
\]
For every nonnegative $G\in L^{q'}$ with
$\|G\|_{q'}=1$, Theorem~\ref{theorem:nonlinear_BL_fact}
gives functions $g_{j,\omega}$ such that
\[
G(x)\leq ((1+\varepsilon)K)^{1/q}
\prod_{j=1}^m g_{j,\omega_j}(x)^{p_j/q}.
\]
Averaging with respect to the probability measures
\[
\frac{f_{j,\omega}(\phi_{j,\omega}(x))}
{F_j(x)}\,{\rm d}\mu_j(\omega)
\]
whenever all $F_j(x)>0$, and applying Jensen's inequality,
we obtain
\[
G(x)\prod_{j=1}^mF_j(x)^{p_j/q}
\leq ((1+\varepsilon)K)^{1/q}
\prod_{j=1}^m
\left(
\int_{\Omega_j}g_{j,\omega}(x)
f_{j,\omega}(\phi_{j,\omega}(x))\,{\rm d}\mu_j(\omega)
\right)^{p_j/q}.
\]
The conclusion follows by integrating, applying
H\"older's inequality and \eqref{eq:nonlinear_BL_int},
and then using duality.
\end{proof}
The marginal estimate \eqref{eq:nonlinear_BL_int} in the proof of
Theorem~\ref{theorem:nonlinear_BL_fact} does not require
any assumption on the Brascamp--Lieb datum.
By rescaling and covering, it yields the following
estimate.

Let $n\geq2$, $A\geq2$, $1\leq k\leq n-1$ and let
$V\subseteq B(0,A)$ be open. Suppose that
$\phi:V\to\R^{n-k}$ is a $C^2$ map satisfying
\begin{equation}\label{eq:curved_assumptions}
\|D\phi\|_\infty,\ \|D^2\phi\|_\infty\leq A,
\qquad
\det(D\phi(x)D\phi(x)^\ast)\geq A^{-2(n-k)}
\end{equation}
for every $x\in V$.
If
\[
V_{A^{-1}}=\{x\in V:B(x,A^{-1})\subseteq V\},
\]
we have that for every convex Lipschitz function $\Phi$
and every nonnegative test function $\psi$
\begin{equation}\label{eq:curved_marginal}
\int_{V_{A^{-1}}}
\det(D^2\Phi(x)|_{\ker D\phi(x)})
\psi(\phi(x))\, {\rm d}x
\leq C_nA^{C_n}\|\nabla\Phi\|_\infty^k\int\psi.
\end{equation}
Indeed, for $z\in V_{A^{-1}}$, let $E=\ker D\phi(z)$.
By \eqref{eq:curved_assumptions},
\[
\|(D\phi(z)|_{E^\perp})^{-1}\|
\leq A^{2(n-k)-1}.
\]
Thus, taking $r=c_nA^{-2(n-k)}$, the map
\[
y\mapsto
\frac1r(D\phi(z)|_{E^\perp})^{-1}
(\phi(z+ry)-\phi(z))
\]
is a sufficiently small $C^2$ perturbation of
$P_{E^\perp}$ on $B(0,4)$.
Recall that the marginal estimate in the proof of
Theorem~\ref{theorem:nonlinear_BL_fact} controls the
determinant of the Hessian restricted to the kernel
of the derivative of the map.
Applying this estimate to the above map and the
potential $r^{-1}\Phi(z+r\,\cdot)$, and returning to
the original coordinates, gives
\eqref{eq:curved_marginal} locally on $B(z,r/2)$
with constant $C_nA^{n-k}$.
Covering $V_{A^{-1}}$ by at most
$C_nA^{n(2(n-k)+1)}$ such balls
gives the desired estimate.

\subsection{Multilinear curved Kakeya--Brascamp--Lieb inequalities}
We may now combine \eqref{eq:curved_marginal} with
the factorisation arguments used in the case of
straight tubes and cylinders in order to establish multilinear curved Kakeya-- and Kakeya--Brascamp--Lieb inequalities. We will also show that the exponent $2$ which appears
in the wedge product in Theorem~\ref{theorem:curved_MK} is necessary for the result to hold, in stark contrast to the straight case, where $1$ is the optimal exponent.

For the results below, let $(\Omega_j,\mu_j)$ be
$\sigma$-finite measure spaces and let
$\phi_{j,\omega}:V\to\R^{n-k_j}$ be measurable
families of $C^2$ maps satisfying
\[
\|D\phi_{j,\omega}\|_\infty,\quad
\|D^2\phi_{j,\omega}\|_\infty\leq A
\]
for all $j$ and almost all $\omega \in \Omega_j$. Let $0<p_j\leq1$ satisfy
\[
\sum_{j=1}^m p_j(n-k_j)=n.
\]
Denote by $\operatorname{BL}(x;\omega_1,\dots,\omega_m)$
the Brascamp--Lieb constant associated with the
linear maps $D\phi_{j,\omega_j}(x)$ and the
exponents $p_j$, with the convention that this
constant is infinite if any of these maps fails
to be surjective.

Notice that if
\begin{equation}\label{eq:curved_BL_completion}
\sup_{x\in V}\sup_{1\leq j\leq m}
\sup_{\omega_j\in\Omega_j}
\inf_{(\omega_i)_{i\neq j}}
\operatorname{BL}(x;\omega_1,\dots,\omega_m)
\leq B,
\end{equation}
then every $D\phi_{j,\omega}(x)$ is surjective and
\[
\det(D\phi_{j,\omega}(x)
D\phi_{j,\omega}(x)^\ast)^{1/2}
\geq A^{n-k_j}(A^nB)^{-1/p_j}.
\]
Indeed, the Brascamp--Lieb constant associated with
the orthogonal projections onto the orthogonal
complements of the kernels is at least $1$, and
for every tuple with finite Brascamp--Lieb constant
we have
\[
\operatorname{BL}(x;\omega_1,\dots,\omega_m)
\geq
\prod_{j=1}^m
\det(D\phi_{j,\omega_j}(x)
D\phi_{j,\omega_j}(x)^\ast)^{-p_j/2}.
\]
The desired bound follows from the upper bounds
on the derivatives and
\eqref{eq:curved_BL_completion}.
Consequently, applying \eqref{eq:curved_marginal}
with $A$ replaced by $(A^n(1+B))^{1/p_j}$, we get
\begin{equation}\label{eq:curved_marginal_BL}
\int_{V_{A^{-1}}}
\det(D^2\Phi(x)|_{\ker D\phi_{j,\omega}(x)})
\psi(\phi_{j,\omega}(x))\,{\rm d}x\\
\leq
C_n(A(1+B))^{C_n/p_j}
\|\nabla\Phi\|_\infty^{k_j}\int\psi.
\end{equation}

The following two results provide an answer to Tao's question \cite{tao2019} on endpoint multilinear Kakeya inequalities for curves.

\begin{theorem}[Multilinear Kakeya for curves]
\label{theorem:curved_MK}
Suppose that $m=n$, $k_j=1$ and $p_j=1/(n-1)$
for every $j$.
Assume that \eqref{eq:curved_BL_completion} holds.
Let $u_{j,\omega}(x)$ be a unit vector spanning
$\ker D\phi_{j,\omega}(x)$. Then
\begin{equation}\label{curved_kakeya_2}
\begin{split}
&\int_{V_{A^{-1}}}
\left(
\int_{\Omega_1\times\cdots\times\Omega_n}
|u_{1,\omega_1}(x)\wedge\cdots\wedge
u_{n,\omega_n}(x)|^2
\prod_{j=1}^n
f_{j, \omega_j}((\phi_{j, \omega_j}(x))
\,{\rm d}(\mu_1\otimes\cdots\otimes\mu_n)
\right)^{\frac1{n-1}}{\rm d}x\\
&\qquad\leq C_n(A(1+B))^{C_n}
\prod_{j=1}^n
\left(\int_{\Omega_j} \int_{\mathbb{R}^{n-1}} f_{j,\omega_j}(y){\rm d}y \,{\rm d}\mu_j(\omega_j)\right)^{\frac1{n-1}}.
\end{split}
\end{equation}
\end{theorem}

\begin{proof}
Let $\Phi$ be the optimal mass transport potential
transporting $G^n\,{\rm d}x$ to the uniform probability
measure on the Euclidean ball of volume $1$, where
$G\geq0$ and $\|G\|_{L^n}=1$.
Thus
\[
\det D^2\Phi(x)=G(x)^n,
\qquad
\|\nabla\Phi\|_\infty\leq C_n.
\]
As in the straight tube case, Hadamard's inequality
gives
\[
G(x)^n
|u_{1,\omega_1}(x)\wedge\cdots\wedge
u_{n,\omega_n}(x)|^2
\leq
\prod_{j=1}^n
\langle D^2\Phi(x)u_{j,\omega_j}(x),
u_{j,\omega_j}(x)\rangle.
\]
On the other hand, by \eqref{eq:curved_marginal_BL},
\[
\int_{V_{A^{-1}}\cap\{|\phi_{j,\omega}|\leq t\}}
\langle D^2\Phi(x)u_{j,\omega}(x),
u_{j,\omega}(x)\rangle\,{\rm d}x
\leq C_n(A(1+B))^{C_n}t^{n-1}.
\]
The conclusion now follows by multiplying the
factorisation inequality by
\[
\prod_{j=1}^n
f_{j, \omega_j}((\phi_{j, \omega_j}(x))
\]
integrating with respect to the parameters, and
applying H\"older's inequality and duality, exactly
as in the straight tube case.
\end{proof}

Similarly, using \eqref{eq:BL_det_restriction} in
place of Hadamard's inequality, we obtain the
following generalisation. 

\begin{theorem}[Kakeya--Brascamp--Lieb for curved cylinders]
\label{curved_MK}
If \eqref{eq:curved_BL_completion} holds, then
\[
\int_{V_{A^{-1}}}\prod_{j=1}^m\left(\int_{\Omega_j} f_{j, \omega_j}((\phi_{j, \omega_j}(x))\,{\rm d}\mu_j(\omega)\right)^{p_j}\,{\rm d}x\]
\[ \leq C_n(A(1+B))^{C_nm}B^2
\prod_{j=1}^m
\left(\int_{\Omega_j} \int_{\mathbb{R}^{n-1}} f_{j,\omega_j}(y){\rm d}y \,{\rm d}\mu_j(\omega_j)\right)^{p_j}.\]

Moreover, if $p_1=\cdots=p_m=p$, then we have
\[
\int_{V_{A^{-1}}}
\left(
\int_{\Omega_1\times\cdots\times\Omega_m}
\operatorname{BL}(x;\omega_1,\dots,\omega_m)^{-2/p}
\prod_{j=1}^m
f_{j, \omega_j}((\phi_{j, \omega_j}(x))
\,{\rm d}(\mu_1\otimes\cdots\otimes\mu_m)
\right)^p {\rm d}x
\]
\[
\leq C_n(A(1+B))^{C_n m}
\prod_{j=1}^n
\left(\int_{\Omega_j} \int_{\mathbb{R}^{n-1}} f_{j,\omega_j}(y){\rm d}y \,{\rm d}\mu_j(\omega_j)\right)^{\frac1{n-1}}.\]
with the convention that $\infty^{-2/p}=0$.
\end{theorem}

\begin{proof}
Let $q=\sum_{j=1}^m p_j$ and let $\Phi$ be the
optimal mass transport potential transporting
$G^{q'}\,{\rm d}x$ to the uniform probability
measure on the Euclidean ball of volume $1$,
where $G\geq0$ and $\|G\|_{L^{q'}}=1$.

By \eqref{eq:BL_det_restriction} and the identity
relating the Brascamp--Lieb constants of the
differentials and those of the orthogonal projections
onto the orthogonal complements of their kernels,
we have
\[
G(x)^q\operatorname{BL}(x;\omega_1,\dots,\omega_m)^{-2}
\leq A^{2n}
\prod_{j=1}^m
\det(D^2\Phi(x)|_{\ker D\phi_{j,\omega_j}(x)})^{p_j}.
\]
The conclusion follows from
\eqref{eq:curved_marginal_BL}
and the same factorisation argument as in the
straight cylinder case.
\end{proof}

\begin{remark}\label{rem:final}
We show that in the two-dimensional case, the exponent $2$ on the wedge product in \eqref{curved_kakeya_2}
is optimal under the stated regularity assumptions. We have $m=2$, and $p_1 = p_2 =1$. We take $\Omega_1=\Omega_2=\{\alpha,\beta\}$ with counting measure. We let $V = (-1,1) \times (-1/2,1/2) \subseteq \mathbb{R}^2$. Fix a parameter $0<t<1/10$. Define maps $\phi_{j \alpha}, \phi_{j \beta}: V \to \mathbb{R}$ by
\[ (\phi_{1 \alpha}(x), \phi_{2 \alpha}(x)) = \left(x_2, x_2-\frac{t}{2}\sin\left(\frac{x_1}{\sqrt t}\right)\right)\]
and
\[ (\phi_{1 \beta}(x), \phi_{2 \beta}(x)) = (x_1+ x_2, x_1- x_2).\] 
These satisfy $\|D^i\phi_{j,\omega}\|_\infty\leq A$ for $i,j=1,2$, uniformly in $t$ and $\omega \in \Omega_j$ for suitable $A$. 

We observe that the corresponding unit vectors $u_{1 \alpha}, u_{2 \alpha}, u_{1 \beta}, u_{2 \beta}$ are given by 
\[ u_{1 \alpha} = (1,0), \; \;  \; \; u_{2 \alpha} = \frac{1}{\sqrt{1 + \frac{t}{4} \cos^2(x_1/\sqrt{t})}}\left(1, \frac{\sqrt{t}}{2}\cos(x_1/\sqrt{t})\right),\]
\[ u_{1 \beta} = 2^{-1/2}(1,-1) \; \;  \mbox {and } \; \; u_{2 \beta} = 2^{-1/2}(1,1).\]
Hence
\[
|(u_{1 \alpha} \wedge u_{2 \alpha})(x)|
=
\frac{\sqrt t|\cos(x_1/\sqrt t)|}
{2\sqrt{1+\frac{t}{4}\cos^2(x_1/\sqrt t)}}, \;\;\;\;\;\; |(u_{1 \alpha } \wedge u_{2 \beta})(x)|
= 2^{-1/2},\]
\[
|(u_{1 \beta} \wedge u_{2 \alpha})(x)|
= \frac{|1 +\sqrt{t}/2\cos(x_1/\sqrt t)|}
{\sqrt{2}\sqrt{1+\frac{t}{4}\cos^2(x_1/\sqrt t)}} \;\;\;\;\;\;\;\mbox{ 
and } \;\;\;\;\;
|(u_{1 \beta} \wedge u_{2 \beta})(x)|
= 1.\]
While we cannot control $|(u_{1 \alpha} \wedge u_{2 \alpha})(x)|$ uniformly from below, we do however have uniform lower bounds on  $|(u_{1 \beta} \wedge u_{2 \alpha})(x)|$, by the smallness of $t$. 
So the maximum of any pair of these four quantities is uniformly bounded below. 
Since the BL constants are associated with the derivatives
of the maps themselves, a change of variables gives
\[
\operatorname{BL}(x;\alpha,\beta)=1,
\]
and
\[
\operatorname{BL}(x;\beta,\alpha)
=
\frac{1}{\left|1+\frac{\sqrt t}{2}
\cos(x_1/\sqrt t)\right|}
\leq 2.
\]
We can therefore conclude that \eqref{eq:curved_BL_completion} is satisfied with $B=2$.

Furthermore, note that we have
\[
[-1,1]\times[-t/2,t/2]
\subseteq
\{|\phi_1|\leq t\}\cap\{|\phi_2|\leq t\}.
\]
Let $f_j(\omega,y)=\1_{\{|y|\leq t\}}$ for every
$\omega\in\Omega_j$. Then $\int f_j=4t$ for $j=1,2$,
while the contribution corresponding to
$(\omega_1,\omega_2)=(\alpha,\alpha)$ alone gives
\[
\int_{V_{A^{-1}}\cap
\{|\phi_1|\leq t\}\cap\{|\phi_2|\leq t\}}
|u_{1 \alpha}\wedge u_{2 \alpha}|^p\,{\rm d}x_1\,{\rm d}x_2
\gtrsim_p t^{1+p/2}.
\]
If $p<2$ then $t^{1+p/2}/t^2\to\infty$ as $t\to0$,
and so the desired estimate cannot hold with any
exponent smaller than $2$.
\end{remark}

The geometric obstruction is that smooth curves may intersect
arbitrarily many times. The first power of the wedge
product accounts for the local transversality of the
fibres, but does not control their intersection
multiplicity. Such a multiplicity is automatically
controlled in the tube setting, and can also
be controlled for algebraic curves of bounded degree.

Hence, in contrast to the straight multilinear Kakeya
inequality, the appearance of the square of the wedge
product in our transport argument is not merely a
limitation of the method. It is necessary in the
general $C^2$ curved setting.

\section{Appendix: Some determinantal inequalities}\label{sec:appendix} 
In this section we give the proofs of the two lemmas, Lemma~\ref{lemma:det} and Lemma~\ref{lemma:det_again} which we stated and used above.

We first give an easy proof of Lemma~\ref{lemma:det}, which follows from the further Lemma~\ref{lemma:further} below, and which is also well-known.
Note that since $A$ is positive-definite, it possesses a logarithm via the spectral theorem. (However, the logarithm will not in general be positive-definite.) 
\begin{lemma}\label{lemma:further}
Let $A:H \to H$ be positive-definite, and let $S:H \to F$ be self-adjoint orthogonal projection onto $F$. Then
\[  \operatorname{tr}\nolimits_{F}(S (\log A) S^\ast) \leq \operatorname{tr}\nolimits_{F} \log (S A S^\ast).\]
\end{lemma}

\medskip
\noindent
Assuming Lemma~\ref{lemma:further}, we have, by the commutative property of the trace,
\[ \operatorname{tr}\nolimits_{H}(S^\ast S \log A) = \operatorname{tr}\nolimits_{F}(S (\log A) S^\ast)\leq \operatorname{tr}\nolimits_{F} \log (S A S^\ast).\]
Therefore,
\[ \log  \det A = \operatorname{tr}\log A = \operatorname{tr} \left(\sum_{j=1}^m \alpha_j S_j^\ast S_j\log A \right) \leq  \sum_{j=1}^m \alpha_j \log \det\nolimits_{F_j} S_j A S_j^\ast\]
\[= \sum_{j=1}^m \log \left(\det\nolimits_{F_j} S_j A S_j^\ast\right)^{\alpha_j} = \log \prod_{j=1}^m  \left(\det\nolimits_{F_j} S_j A S_j^\ast\right)^{\alpha_j},\]  
as needed for Lemma~\ref{lemma:det}. 

\medskip
\noindent
Now we give a proof of Lemma~\ref{lemma:further}. It uses the concavity of the logarithm, Jensen's inequality and the spectral theorem, and the fact that $S$ is exactly a projection.

\medskip
\noindent
{\em Proof of Lemma~\ref{lemma:further}.}
Since $A$ is positive-definite we can write 
\[ A = \sum_{i=1}^n \lambda_i e_i \otimes e_i\] 
 where $\{e_i\}$ forms an orthonormal basis of $H$ and $\lambda_i >0$, so that for $x \in H$ we have
 \[  Ax = \sum_{i=1}^n \lambda_i \langle x, e_i \rangle e_i \mbox{ and } (\log A)x = \sum_{i=1}^n \log \lambda_i \, \langle x, e_i \rangle e_i.\]
 And since $SAS^\ast$ is nonnegative we can write 
\[ SAS^\ast = \sum_{j=1}^m \mu_j v_j \otimes v_j\] 
 where $\{v_j\}$ forms an orthonormal basis of $F$ and $\mu_j >0$, so that for $v \in F$ we have 
 \[  SAS^\ast v = \sum_{j=1}^m \mu_j \langle v, v_j \rangle v_j \mbox{ and } \log (SAS^\ast) v = \sum_{j=1}^m \log \mu_j \, \langle v, v_j \rangle v_j.\]

\medskip
\noindent
On the other hand, for $v \in F$, using the fact that $S$ is projection onto $F$, 
\[ S AS^\ast v = SA v = S\left(\sum_{i=1}^n \lambda_i \langle v, e_i \rangle e_i\right) = \sum_{i=1}^n \lambda_i \langle v, e_i \rangle S e_i \]
\[= \sum_{i=1}^n \lambda_i \langle v, e_i \rangle \sum_{j=1}^m \langle v_j, e_i \rangle v_j = \sum_{j=1}^m\left(\sum_{i=1}^n \lambda_i \langle v, e_i \rangle\langle v_j, e_i \rangle\right) v_j.\]
Setting $v = v_k$ we get
\[ S AS^\ast v_k = \sum_{j=1}^m\left(\sum_{i=1}^n \lambda_i \langle v_k, e_i \rangle\langle v_j, e_i \rangle\right) v_j.\]
Comparing this with 
\[  SAS^\ast v_k = \mu_k v_k,\]
we find that 
\[ \mu_k = \sum_{i=1}^n \lambda_i \langle v_k, e_i \rangle\langle v_k, e_i \rangle = \sum_{i=1}^n \lambda_i \langle v_k, e_i \rangle^2.\]

\medskip
\noindent
Similarly to the derivation of the formula for $SAS^\ast v_k$, we have
\[ S(\log A)S^\ast v_k = \sum_{j=1}^m\left(\sum_{i=1}^n \log\lambda_i \langle v_k, e_i \rangle\langle v_j, e_i \rangle\right) v_j,\]
so that 
\[ \langle S(\log A)S^\ast v_k, v_k\rangle = \sum_{i=1}^n \log\lambda_i \langle v_k, e_i \rangle\langle v_k, e_i \rangle = \sum_{i=1}^n \log\lambda_i \langle v_k, e_i \rangle^2.\]

\medskip
\noindent
On the other hand,
\[ \langle \log(SAS^\ast) v_k, v_k \rangle = \log \mu_k = \log\left(\sum_{i=1}^n \lambda_i \langle v_k, e_i \rangle^2\right).\]
By Jensen's inequality and concavity of the logarithm we have 
\[ \sum_{i=1}^n \log\lambda_i \langle v_k, e_i \rangle^2 \leq \log\left(\sum_{i=1}^n \lambda_i \langle v_k, e_i \rangle^2\right),\]
since for all $k$ we have $\sum_{i=1}^n \langle v_k, e_i \rangle^2=\|v_k\|^2=1$.

\medskip
\noindent
Consequently 
\[ \langle S(\log A)S^\ast v_k, v_k\rangle \leq  \langle \log(SAS^\ast) v_k, v_k\rangle,\]
and summing this in $k$ yields the desired inequality for traces.
\qed

We now turn to Lemma~\ref{lemma:det_again}, which we restate for convenience. We recall that $T_j$ are cylinders with associated $E(T_j)\in G(n,k_j)$, and that $0<p_j\leq1$ satisfy
\[
\sum_{j=1}^m p_j(n-k_j)=n,
\]
and we set $q=\sum_{j=1}^m p_j \geq 1$.
We recall that we denote by $\operatorname{BL}(T_1,\dots,T_m)$
the Brascamp--Lieb constant associated to the orthogonal
projections onto $E(T_j)^\perp$ and the exponents $p_j$.

\begin{lemma}\label{lemma:det_again_again}
Let $S_j$ denote the orthogonal projection onto
$E(T_j)^\perp$. Then for every
positive-definite $A:\R^n\to\R^n$ we have
\begin{equation}\label{eq:BL_det_again}
\det A
\leq
\operatorname{BL}(T_1,\dots,T_m)^2
\prod_{j=1}^m
(\det(S_jAS_j^\ast))^{p_j}
\end{equation}
and
\begin{equation}\label{eq:BL_det_restriction_again}
(\det A)^{q-1}
\leq
\operatorname{BL}(T_1,\dots,T_m)^2
\prod_{j=1}^m
(\det(A|_{E(T_j)}))^{p_j}.
\end{equation}
\end{lemma}

\begin{proof}
Since
\[
\operatorname{tr}\left(
A^{1/2}\left(\sum_{j=1}^m p_j S_j^\ast
(S_jAS_j^\ast)^{-1}S_j\right)A^{1/2}
\right)
=\sum_{j=1}^m p_j(n-k_j)=n,
\]
the arithmetic-geometric mean inequality gives
\[
\frac{\det A}
{\displaystyle\prod_{j=1}^m
(\det(S_jAS_j^\ast))^{p_j}}
\leq
\frac{\displaystyle\prod_{j=1}^m
(\det(S_jAS_j^\ast))^{-p_j}}
{\displaystyle\det\left(
\sum_{j=1}^m p_j S_j^\ast
(S_jAS_j^\ast)^{-1}S_j\right)}
\leq \operatorname{BL}(T_1,\dots,T_m)^2,
\]
where the last inequality follows directly from the
definition of the Brascamp--Lieb constant restricting
to gaussians. This establishes \eqref{eq:BL_det_again}.

\noindent
Replacing $A$ by $A^{-1}$ in \eqref{eq:BL_det_again} and
using the identity
\[
\det(S_jA^{-1}S_j^\ast)
=\frac{\det(A|_{E(T_j)})}{\det A},
\]
we obtain, recalling that $q = \sum_{j=1}^m p_j$, the second desired inequality \eqref{eq:BL_det_restriction_again}.

\end{proof}
\section{Statement on AI usage}
Generative AI was not used in any stage of the preparation of this paper other than in generating LaTeX code from hand-written notes. 
With the exception of the final Remark~\ref{rem:final}, the main results of the paper were obtained during the summer and early autumn of 2026. Dissatisfaction with the exponent $2$ occurring in the suboptimal multilinear Kakeya theorem, Corollary~\ref{cor:suboptMK}, had led us to delay dissemination. The appearance of 
\cite{he2026endpointcurvedkakeyabrascampliebinequalities} prompted us to announce our results now, and indeed to realise that in the setting of general curves in Theorem~\ref{theorem:curved_MK}, the exponent $2$ on the wedge product term is actually required. We have been able to pay less attention to expository detail than we would ideally have wished.
\bibliographystyle{plain}

\bibliography{BC}
\end{document}